\documentclass[a4paper,11pt]{amsart}

\usepackage{amssymb, amsmath, amsthm}
\usepackage[final,hidelinks]{hyperref}
\usepackage[a4paper, centering]{geometry}
\hypersetup{
  pdftitle={Uniqueness for scalar conservation laws with divergence-measure flux},
  pdfauthor={Graziano Crasta and Virginia De Cicco},
  pdfsubject={Scalar conservation laws with discontinuous flux},
  pdfkeywords={conservation laws, divergence-measure fields, normal traces, kinetic formulation, uniqueness}
}

\allowdisplaybreaks

\def\uh{\hat{u}}
\def\fe{f_{\epsilon}}
\def\one{\mathbf{1}}

\newcommand{\aac}{<\!\!<}
\newcommand{\defeq} {:=}
\newcommand{\meantext}[1]{\,-\hskip-0.88em\int_{#1}} % average integral in text

\newcommand{\res}{\mathop{\hbox{\vrule height 7pt width .5pt depth 0pt
\vrule height .5pt width 6pt depth 0pt}}\nolimits} % restriction of a measure

\def\Resto{\mathcal{R}}
\def\DM{{\mathcal{DM}^{\infty}}}
\newcommand*{\BVL}[1][\R^n]{BV(#1)\cap L^{\infty}{(#1)}}
\def\radonh{\mathcal{M}_{\mathcal{H}}(\Omega)}
\newcommand{\f}{\vartheta}
\newcommand{\F}{F}

\def\vv{{\bf v}}
\def\pscal#1#2{\left\langle #1,\, #2 \right\rangle}

\DeclareMathOperator{\spt}{spt}
\DeclareMathOperator{\Div}{div}
\DeclareMathOperator{\sign}{sign}

\newcommand{\M}[1]{\mathcal{#1}}
\renewcommand{\H}{\M{H}}
\renewcommand{\L}{\M{L}}

\newcommand{\N}{\mathbb{N}}
\newcommand{\R}{\mathbb{R}}
\newcommand{\Q}{\mathbb{Q}}
\newcommand{\Haus}[1]{\mathcal{H}^{#1}} % Hausdorff measure
\newcommand{\Leb}[1]{\mathcal{L}^{#1}} % Lebesgue measure
\newcommand{\eps}{\epsilon}
\newcommand{\W}{W}
\newcommand{\LLN}{{\mathcal L}^n}

\newcommand{\B}{\boldsymbol{B}}
\newcommand{\A}{\boldsymbol{A}}

\renewcommand{\a}{\boldsymbol a}
\newcommand{\bsmall}{\boldsymbol b}

\newcommand{\eeta}{\boldsymbol \eta}

\DeclareMathOperator{\Tr}{Tr}
\newcommand*{\Trace}[3][\pm]{\Tr^{#1}(#2, #3)}
\newcommand*{\Trp}[2]{\Trace[+]{#1}{#2}}
\newcommand*{\Trm}[2]{\Trace[-]{#1}{#2}}
\newcommand*{\jump}[1]{\Theta_{#1}}

\numberwithin{equation}{section}% equations numbered by section
\newcommand{\Bh}{\widehat{\B}}% space-time flux (v,B(x,v))
\newcommand{\alphab}{\boldsymbol\alpha}% space-time field (1,b(x,v))

\newtheorem{theorem}{Theorem}[section]
\newtheorem{lemma}[theorem]{Lemma}
\newtheorem{proposition}[theorem]{Proposition}
\theoremstyle{definition}
\newtheorem{definition}[theorem]{Definition}
\theoremstyle{remark}
\newtheorem{remark}[theorem]{Remark}
\newtheorem{example}[theorem]{Example}

\begin{document}

\author[G.~Crasta]{Graziano Crasta}
\address{Dipartimento di Matematica Guido Castelnuovo, Sapienza Università di Roma\\
Piazzale Aldo Moro 5 -- I-00185 Roma (Italy)}
\email{graziano.crasta@uniroma1.it}
\author[V.~De Cicco]{Virginia De Cicco}
\address{Dipartimento di Scienze di Base e Applicate per l'Ingegneria, Sapienza Università di Roma\\
Via Antonio Scarpa 16 -- I-00161 Roma (Italy)}
\email{virginia.decicco@uniroma1.it}

\date{December 27, 2026}

\title[Uniqueness for conservation laws with divergence-measure flux]{Uniqueness for scalar conservation laws
with divergence-measure flux}
\begin{abstract}
We prove $L^1$-contraction, and hence uniqueness, for bounded entropy solutions of the scalar conservation law
\[
u_t+\Div_x[\B(\cdot,u)]=0,\qquad
\B(x,v)=\int_0^v\bsmall(x,w)\,dw,
\]
that are continuous in time with values in $L^1(\R^n)$ and whose spatial total variation is integrable in time.
The field $\bsmall$ is bounded and depends continuously on $v$ in the $L^\infty$ norm, uniformly on bounded intervals.
Its divergences in $x$ have no Cantor part and are dominated by a finite measure
whose set $\mathcal N$ of positive upper $(n-1)$-dimensional density is countably $\H^{n-1}$-rectifiable and has finite $\H^{n-1}$ measure.
We require neither spatial $BV$ regularity of the flux nor strong traces of $\bsmall$ on $\mathcal N$.
The weak normal traces $B^\pm$ of $\B(\cdot,v)$ on $\mathcal N$ admit representatives of class $C^1$ in $v$,
and the entropy condition on $\mathcal N$ is expressed through them, at a value between the one-sided traces of $u$.
It holds for some such value if and only if the one-sided traces of $u$ belong to the vanishing-viscosity germ of Andreianov, Karlsen and Risebro.
The proof is based on an equivalent kinetic formulation and on regularization in velocity.
An example shows a time-dependent solution crossing an interface on which the flux has no strong traces.
We do not address existence.
\end{abstract}


\maketitle

\section{Introduction}

We consider the scalar conservation law
\begin{equation}\label{f:intro}
u_t+\Div_x[\B(\cdot,u)]=0\,,\qquad (t,x)\in(0,T)\times\R^n,
\end{equation}
where $\B(x,v)=\int_0^v\bsmall(x,w)\,dw$ may be discontinuous in $x$ and may even fail to have locally bounded variation.
We prove $L^1$-contraction for entropy solutions of \eqref{f:intro} using weak normal traces of the flux
on the set where the singular part of its spatial divergence is concentrated.

Conservation laws with fluxes depending discontinuously on $x$ describe, for instance,
traffic flow on roads with varying conditions, two-phase flow in heterogeneous porous media,
and sedimentation processes
(see \cite{AKR,AP,GNPT} and the references therein).
For smooth fluxes, existence and uniqueness of entropy solutions go back to Kru\v{z}kov \cite{Kruz}.
We follow the kinetic approach of Lions, Perthame and Tadmor \cite{LPT} (see also \cite{Pert1,Pertbook}).

When the flux is discontinuous in $x$, the Rankine--Hugoniot condition at a discontinuity of the flux
does not select a unique solution, and an additional admissibility criterion is needed.
In one space dimension the theory is well developed
\cite{AMV,AP,disc0,CEK,Cocl,Die,disc8,Mitr-DCDS,Mitr}.
The theory of $L^1$-dissipative germs of Andreianov, Karlsen and Risebro \cite{AKR}
provides a common framework in which the vanishing-viscosity germ plays a distinguished role.

For results in several space dimensions we refer to \cite{AnMitr,CD2,CDD,CDDG,Mitr-multi,Pan,Pan1},
and to \cite{BGS,GSWZ} for fluxes that are discontinuous also in the unknown.
Dalibard \cite{Dal,Dal2} developed the kinetic approach for fluxes regular in $x$.
Together with G.~De~Philippis \cite{CDD}, we proved the equivalence of entropy and kinetic solutions and the $L^1$-contraction for $BV$ entropy solutions
under the $SBV$ and regularity assumptions (H1)--(H7) recalled in Appendix~\ref{app:CDD}.
The $SBV$ assumption was relaxed in \cite[Theorem~5.5]{CD2},
where $\bsmall(\cdot,v)$ is a locally bounded divergence-measure field without Cantor part for a.e.\ $v$.
That result requires, in addition, that $\bsmall(\cdot,v)$ admit strong traces on the discontinuity set,
that its averages on small balls converge $\H^{n-1}$-a.e.\ outside this set,
and that the absolutely continuous part of $\Div_x\bsmall(\cdot,v)$ be Lipschitz continuous with respect to $v$.

We dispense with these additional assumptions and require no spatial $BV$ regularity of the flux,
but we impose global bounds on $\bsmall$ and on the divergences $\Div_x\bsmall(\cdot,v)$.
We assume that $\bsmall$ is bounded, that $\Div_x\bsmall(\cdot,v)$ is a measure without Cantor part for every $v$,
and that the least upper bound $\sigma$ of the measures $|\Div_x\bsmall(\cdot,v)|$ is finite.
The set $\mathcal N$ of points of positive upper $(n-1)$-dimensional density of $\sigma$
is assumed to be countably $\H^{n-1}$-rectifiable with finite $\H^{n-1}$ measure.
We also assume that $v\mapsto\bsmall(\cdot,v)$ is uniformly continuous on bounded intervals in the $L^\infty$ norm.
The assumptions listed in \cite[Section~5]{CD2} impose only local boundedness on $\bsmall$, although a global bound,
the constant $M$, appears in \cite[(24)]{CD2}. Local boundedness alone does not ensure the contraction on $\R^n$ (see Remark~\ref{r:CD2}).
See Section~\ref{s:ipo} for the precise assumptions (b1)--(b8) and Appendix~\ref{app:CDD} for a comparison with \cite{CD2,CDD}.
Example~\ref{ex:flux} provides fluxes that satisfy our assumptions, but neither those of \cite{CDD} nor those of \cite{CD2}.
In dimensions $n\geq2$, the flux may fail to have locally bounded variation in $x$.
In one dimension every bounded field whose divergence is a finite measure is locally of bounded variation, but we can still
dispense with (H7) of \cite{CDD}, as shown in Remark~\ref{r:CDD}(c).

Following \cite{CDD}, we work with solutions
\[
 u\in C([0,T];L^1(\R^n))\cap L^\infty((0,T)\times\R^n)\cap L^1((0,T);BV(\R^n)).
\]
Throughout the paper the last condition means that $u(t,\cdot)\in BV(\R^n)$ for a.e.\ $t$ and
\[
 \int_0^T |D_xu(t,\cdot)|(\R^n)\,dt<\infty .
\]
Entropy solutions are defined through the inequalities \eqref{f:distr}, in which the singular part of $\Div_x\B$
is evaluated by weak normal traces of $\B(\cdot,v)$ on $\mathcal N$ at a \emph{good} representative $\uh$ of $u$,
that is, a representative lying between the one-sided traces of $u$.
The interface consequences of these inequalities, including their relation to vanishing-viscosity admissibility,
are discussed in Section~\ref{s:analysis} (see in particular Proposition~\ref{r:VV}).

Our main result, Theorem~\ref{thm:uniquenessentropic}, is $L^1$-contraction for entropy solutions under assumptions (b1)--(b8) of Section~\ref{s:ipo}.
More precisely, any two such solutions $u_1,u_2$ satisfy
\[
\int_{\R^n}|u_1(t,x)-u_2(t,x)|\,dx\le \int_{\R^n}|u_1(0,x)-u_2(0,x)|\,dx
\qquad\forall t\in[0,T],
\]
so uniqueness holds for solutions in the stated class.
Theorem~\ref{thm:uniquenessentropic} recovers \cite[Theorem~3.5]{CDD} for fluxes vanishing at $v=0$.
Indeed,
fluxes $\A$ satisfying (H1)--(H7) of \cite{CDD} and $\A(\cdot,0)=0$ satisfy (b1)--(b8), and the restriction to good representatives
entails no loss of generality (see Remark~\ref{r:CDD} in Appendix~\ref{app:CDD}, where it is also observed that the normalization $\A(\cdot,0)=0$
is not restrictive when $\Div_x\A(\cdot,0)=0$).

The proof follows the kinetic strategy of \cite{CDD,Dal,Pert1,Pertbook}.
We first show that entropy solutions coincide with kinetic solutions (Theorem~\ref{equivalence}).
We then regularize the kinetic equation in $v$, estimate the commutators (Proposition~\ref{fepsilon}),
and compute explicitly the interaction terms concentrated on $(0,T)\times\mathcal N$ (Lemma~\ref{prop.19}, Proposition~\ref{uniqueness1}).
Thanks to the good representatives, the final sign condition follows from the Rankine--Hugoniot condition
and four elementary inequalities on $\mathcal N$ (Section~\ref{s:uniqueness}).
With respect to \cite{CDD} and \cite{CD2}, two ingredients are new.
First, the one-sided limits (strong traces) of the flux on $\mathcal N$ are replaced by the weak normal traces $B^\pm(x,v)$.
For each $v$ these are defined only $\H^{n-1}$-a.e.\ on $\mathcal N$. We construct representatives of class $C^1$ in $v$
outside an $\H^{n-1}$-null set independent of $v$ (Section~\ref{ss:traces}, Lemma~\ref{l:traces}), as the interface computations require.
Second, the entropy inequalities are evaluated at a good representative $\uh$ of $u$.
On $\mathcal N$ they are then equivalent to the conditions of \cite{AKR} with intermediate state $\uh$,
and the one-sided traces of $u$ belong to the vanishing-viscosity germ if and only if these conditions hold for some intermediate state
(Proposition~\ref{r:VV}).
The relation with this germ was already pointed out in \cite[Remark~3.3]{CDD} when the flux has one-sided limits.
Here it only involves weak normal traces.
The chain rules of \cite{ACDD,CD2} are replaced by the theory of normal traces and pairings
for divergence-measure fields \cite{ACM,Anz,ChenFrid,CTZ,CD3,CD4,CDM}.
We estimate the spatial commutator using the density of $\Div_x\bsmall(\cdot,v)$ with respect to $\sigma$
for almost every $v$ (Proposition~\ref{fepsilon}).
We also correct the normalization used in the construction of the kinetic defect measure in \cite[(48)]{CDD}
for fluxes vanishing at $v=0$ (Remark~\ref{r:normalization}).

Uniqueness in several space dimensions has also been obtained by other methods.
For non-degenerate fluxes of bounded variation in $x$, Mitrovi\'c
\cite[Corollary~2.3 and Theorem~3.3]{Mitr-wp} proves well-posedness under geometric assumptions
that allow smooth interfaces to meet on $\H^{n-1}$-negligible sets.
When they do meet, uniqueness holds in the class of solutions obtained by a suitable approximation
\cite[Definition~3.2]{Mitr-wp}.
In \cite{Mitr-wp2}, existence, uniqueness and local $L^1$-stability are obtained without a non-degeneracy condition on the physical space-time flux.
The assumptions include an invariant interval and a locally finite family of $C^2$ interfaces,
whose intersections and singular points lie in a closed $\H^{n-1}$-negligible set.

For fluxes $g(\beta(x,u))$ with $\beta$ a Carath\'eodory function strictly increasing in $u$,
adapted entropies yield uniqueness under the growth and continuity assumptions of \cite[(3), Theorem~3 and Remark~2]{Pan},
without requiring spatial $BV$ regularity or traces of the flux.
See \cite[Theorem~4.1]{AP} for the original one-dimensional theory and \cite[Remark~2, (56)--(57)]{Pan}
for sufficient conditions on the moduli of continuity in several dimensions.
Adapted entropies and the criterion used here can select different solutions, as illustrated in Remark~\ref{r:adapted} below.

We do not address existence. For fluxes that are not aligned at the interface, vanishing-viscosity approximations may even generate a singular measure in the limit \cite{Zaj}.

As in \cite{CDD}, uniqueness is proved in the class of solutions with
$u\in L^1((0,T);BV(\R^n))$. In one space dimension $BV$ bounds are available for relevant classes of discontinuous fluxes
(see \cite{ADGV}, and \cite{PicTou} for adapted entropy solutions in the sense of \cite{AP});
in several space dimensions, if the flux is not of bounded variation in $x$, the requirement $u(t,\cdot)\in BV(\R^n)$
may fail even for linear transport (see Remark~\ref{rmk:commenti}(a)). On the other hand, Example~\ref{ex:stationary} shows
that the uniqueness class still contains nontrivial solutions which are not constant in regions where the flux is not of bounded variation.
In Example~\ref{ex:evolution} a time-dependent solution crosses an interface on which the flux has no strong traces.

Under the hypotheses of \cite{CDDG}, including genuine nonlinearity, bounded weak entropy solutions admit generalized traces and satisfy a generalized Kato inequality \cite[Theorems~2.5 and~2.6]{CDDG}.
These results yield uniqueness of $\mathcal G$-entropy solutions for a prescribed family of dissipative germs \cite[Theorem~2.9]{CDDG}.
We leave the extension of our approach to bounded entropy solutions without spatial $BV$ regularity to future work.

Sections~\ref{sec:prelim} and~\ref{sec:prel} introduce normal traces and the assumptions on the flux.
Section~\ref{s:formulation} treats weak solutions.
Section~\ref{s:entropy} defines good representatives and entropy solutions and states the main contraction theorem.
We derive the interface conditions in Section~\ref{s:RH} and the kinetic formulation in Section~\ref{s:kinetic}.
Sections~\ref{s:prelim} and~\ref{s:uniqueness} contain the regularization estimates and the proof of contraction.
Appendix~\ref{app:W} computes the interaction terms on $\mathcal N$.
Appendix~\ref{app:CDD} compares our assumptions with those of \cite{CD2,CDD}.

\section{Divergence-measure fields and normal traces}\label{sec:prelim}
Throughout the paper, $\Omega$ denotes an open subset of $\R^n$,
and $\radonh$ denotes the space of finite Radon measures on $\Omega$ vanishing on $\H^{n-1}$-negligible sets.
The results recalled in this section hold, with the obvious changes, in every dimension, and will also be applied in $\R^{n+1}$.

We denote by \(\DM(\Omega)\) the space of all
vector fields
\(\B\in L^\infty(\Omega, \R^n)\)
whose distributional divergence, defined by
\[
\int_\Omega \varphi\, d\Div\B = -\int_{\Omega} \B\cdot\nabla\varphi\, dx \qquad
\forall \varphi\in C^1_c(\Omega),
\]
 is a finite Radon measure in \(\Omega\).

The basic properties of such vector fields are collected in the following proposition.

\begin{proposition}\label{p:basicVF}
Let \(\B\in\DM(\Omega)\), and define
\begin{equation}\label{f:jump0}
\jump{ \Div\B}
:= \left\{
x\in\Omega:\
\limsup_{r \to 0+}
\frac{|\Div \B| (B_r(x))}{r^{n-1}} > 0
\right\}.
\end{equation}
Then:
\begin{itemize}
\item[(i)] \(\Div\B \in\radonh\);
\item[(ii)] $\jump{\Div\B}$ is a Borel set, \(\sigma\)-finite with respect to
\(\mathcal H^{n-1}\);
\item[(iii)]\(
\Div\B = \Div^a\B + \Div^c\B + \Div^j\B,
\)
where \(\Div^a\B\) is absolutely continuous with respect to \(\LLN\),
$\Div^c\B\perp\LLN$, \(\Div^c\B (E) = 0\) for every Borel set \(E\) with \(\mathcal H^{n-1}(E) < +\infty\),
and the jump part has the form
\[
 \Div^j\B = g_{\B}\,\H^{n-1}\res\jump{\Div\B},
 \qquad g_{\B}\in L^1(\jump{\Div\B},\H^{n-1}).
\]
\end{itemize}
\end{proposition}
\begin{proof}
The main property (i) is proved in \cite[Proposition 3.1]{ChenFrid}.
The decomposition then follows from \cite[Proposition~2.3]{ADM}.
\end{proof}

The measures $\Div^j\B$ and $ \Div^c\B $ are called, respectively,
the \textsl{jump part} and the \textsl{Cantor part}
of the measure $\Div\B$, while $\jump{ \Div\B}$ is referred to
as the \textsl{jump set} of $\Div\B$.

\medskip
It is proved in \cite{ACM} that every $\B\in\DM(\Omega)$ admits weak normal traces on a countably \(\H^{n-1}\)-rectifiable set \(\Sigma\subset\Omega\).
To fix notation, we briefly recall how the weak normal traces are defined.

Choose oriented hypersurfaces $(\Sigma_i)_{i\in\N}$ covering $\Sigma$ up to an $\H^{n-1}$-null set,
and Borel sets $N_i\subseteq\Sigma\cap\Sigma_i$ satisfying the following properties.
\begin{itemize}
	\item[(R1)] Each \(\Sigma_i\) is an \textsl{oriented} \(C^1\) hypersurface, equipped
	with its classical normal vector field \(\nu_{\Sigma_i}\).

	\item[(R2)] The sets \(N_i\subseteq \Sigma_i\) are pairwise disjoint, and \(\mathcal H^{n-1}(\Sigma\setminus \bigcup_i N_i) = 0\).

	\item[(R3)] For every $i\in\N$, there exist two open, bounded sets \(\Omega_i, \Omega'_i\Subset\Omega\) with \(C^1\) boundary,
	whose exterior normal vectors we denote by \(\nu_{\Omega_i}\) and \(\nu_{\Omega_i'}\), such that
	\(N_i\subseteq \partial\Omega_i \cap \partial\Omega'_i\),
	and
	\[
	\nu_{\Sigma_i}(x) = \nu_{\Omega_i}(x) = -\nu_{\Omega'_i}(x)
	\qquad \forall x\in N_i.
	\]
\end{itemize}

For every open set \(\Omega'\Subset\Omega\) of class \(C^1\),
the trace of the normal component of \(\B\) on \(\partial\Omega'\)
can be defined in the sense of distributions by
\begin{equation*}
	\pscal{\Trace[]{\B}{\partial\Omega'}}{\varphi}
	:= \int_{\Omega'} \B\cdot \nabla\varphi\, dx + \int_{\Omega'} \varphi\, d\Div\B,
	\qquad
	\forall\varphi\in C^\infty_c(\Omega).
\end{equation*}
It can be proved (see \cite{ACM}) that this distribution is
induced by an \(L^\infty\) function on
\(\partial\Omega'\), still denoted by \(\Trace[]{\B}{\partial\Omega'}\), satisfying
\begin{equation}\label{f:infestrace}
	\|\Trace[]{\B}{\partial\Omega'}\|_{L^\infty(\partial\Omega'; \mathcal H^{n-1} \res \partial\Omega')}
	\leq \|\B\|_{L^\infty(\Omega')}.
\end{equation}
We fix an orientation on \(\Sigma\) by setting
\[
\nu_{\Sigma}(x) := \nu_{\Sigma_i}(x), \qquad \mathcal H^{n-1}-\text{a.e. on}\  N_i
\]
and we define the weak normal traces of \(\B\) on \(\Sigma\)  by
\[
\Trm{\B}{\Sigma} := \Tr(\B, \partial\Omega_i),
\quad
\Trp{\B}{\Sigma} := -\Tr(\B, \partial\Omega'_i),
\qquad
\mathcal H^{n-1}-\text{a.e.\ on}\ N_i.
\]
Thus $\Trp{\B}{\Sigma}$ is the normal trace on the side of $\Sigma$ towards which $\nu_\Sigma$ points,
and $\Trm{\B}{\Sigma}$ the one on the opposite side.
By \cite[Proposition 3.2]{ACM},
for a fixed orientation these definitions are independent of the choice
of $\Sigma_i$ and $N_i$.

Both normal traces belong to $L^\infty(\Sigma,\H^{n-1}\res\Sigma)$, and
\begin{equation}\label{f:trA}
	\Div \B \res\Sigma =
	\left[\Trp{\B}{\Sigma} - \Trm{\B}{\Sigma}\right]
	\, {\mathcal H}^{n-1} \res\Sigma
\end{equation}
(see \cite[Proposition~3.4]{ACM}).
In particular, by \eqref{f:infestrace},
$|\Div\B|(\Sigma) \leq 2 \|\B\|_\infty \Haus{n-1}(\Sigma)$.

In what follows, we use the notation
\begin{equation}\label{f:trstar}
\Trace[*]{\B}{\Sigma}:= \frac{\Trp{\B}{\Sigma} + \Trm{\B}{\Sigma}}{2}.
\end{equation}

For instance, if $E$ is a bounded open set of class $C^1$, $\Sigma=\partial E$ is oriented by the inward normal $\widetilde\nu_E$,
and $\B$ is piecewise $C^1$, with continuous extensions $\B_i$ to $\overline E$ and $\B_e$ to $\R^n\setminus E$, then
$\Trp{\B}{\partial E}=\B_i\cdot\widetilde\nu_E$ and $\Trm{\B}{\partial E}=\B_e\cdot\widetilde\nu_E$.

\section{Assumptions on the flux and tools}\label{sec:prel}

\subsection{Assumptions}
\label{s:ipo}
Let $\bsmall\colon\R^n\times\R\to\R^n$ satisfy the following assumptions.
\begin{itemize}
	\setlength\itemsep{4pt}
	\item[(b1)]
$\bsmall$ is Borel and essentially bounded on $\R^n\times\R$. We denote by $\|\bsmall\|_\infty$ its essential supremum.
	\item[(b2)]
For \(\LLN\)-a.e.\ \(x\in\R^n\), the map
	\(v \mapsto\bsmall(x,v)\) is continuous in \(\R\).
	\item[(b3)]
For every \(v\in\R\), the map
	\(x \mapsto\bsmall(x,v)\) belongs to $\DM(\R^n)$.
	\item[(b4)]
	The least upper bound of the measures
 	$|\Div_x \bsmall(\cdot,v)|$,
\[\sigma\defeq \bigvee_{v\in \R} |\Div_x \bsmall(\cdot,v)|\,,\]
is a Radon measure.
\item[(b5)] For every \(v\in \R\),  $\Div^c_x \bsmall(\cdot,v)=0$.
\item[(b6)] The set
\begin{equation}\label{def:N}
\mathcal N:=\Big\{x\in \R^n: \limsup_{r \to 0} \frac{\sigma(B_r(x))}{r^{n-1}}>0\Big\}
\end{equation}
is a countably $\H^{n-1}$-rectifiable set and
$\H^{n-1}(\mathcal N)<+\infty$.
\item[(b7)] $\sigma(\R^n)<+\infty$.
\item[(b8)] For every $M>0$ there exists a continuous modulus of continuity $\omega_M$, nondecreasing with respect to $M$, such that
\[
\|\bsmall(\cdot,v)-\bsmall(\cdot,w)\|_{L^\infty(\R^n)}\leq \omega_M(|v-w|)
\qquad\forall v,w\in[-M,M] .
\]
\end{itemize}
By Fubini's theorem and (b2), there is a single $\Leb{n}$-null set $E$ such that
$|\bsmall(x,v)|\leq\|\bsmall\|_\infty$ for all $x\notin E$ and all $v\in\R$.
Setting $\bsmall$ equal to zero for all $v$ on a Borel null set containing $E$
preserves each spatial section up to $\Leb{n}$-a.e.\ equality, as well as (b2)--(b8).
In the following we use such a version, so that $|\bsmall|\leq\|\bsmall\|_\infty$ everywhere.
To emphasize that we are dealing with a family of $\DM$ fields parametrized by $v$,
we write
\(
\bsmall_v:=\bsmall(\cdot,v)\) and \(
\B_v:=\B(\cdot,v)\), where $\B$ is defined in \eqref{f:B} below.

For every Borel set $E$, \cite[Definition~1.68]{AFP} gives
\[
\bigvee_{v\in \R} |\Div_x \bsmall(\cdot,v)| (E)=\sup \left\{ \sum_{v\in T}|\Div_x \bsmall(\cdot,v)|(E_v) \right\}
\]
where the supremum is taken over all finite or countable sets $T\subset\R$ and all partitions
$(E_v)_{v\in T}$ of $E$ into pairwise disjoint Borel sets.
In particular, $\Div_x\bsmall(\cdot,v)\ll\sigma$ for every $v\in\R$,
and $\sigma$ vanishes on $\H^{n-1}$-negligible sets.
Since $|\Div_x \bsmall(\cdot,v)|\leq\sigma$, by \eqref{f:jump0} and \eqref{def:N}
we have $\jump{\Div_x\bsmall(\cdot,v)}\subseteq\mathcal N$ for every $v\in\R$.
Moreover, $\sigma\res(\R^n\setminus\mathcal N)\ll\Leb{n}$:
indeed, if $\Leb{n}(E)=0$ and $E\cap\mathcal N=\emptyset$, then for every partition $(E_v)$ of $E$
we have $|\Div_x\bsmall_v|(E_v)=|\Div^j_x\bsmall_v|(E_v)=0$ by (b5), since $\jump{\Div_x\bsmall_v}\subseteq\mathcal N$.

\begin{remark}\label{r:b8}
Assumption (b8) is a local version of assumption (H3) of \cite{CDD}, where the modulus of continuity does not depend on $M$.
It implies (b2) up to the choice of a representative of $\bsmall$: choosing representatives of $\bsmall(\cdot,q)$, $q\in\mathbb Q$,
and extending $q\mapsto\bsmall(x,q)$ by uniform continuity outside an $\Leb{n}$-null set,
one obtains a Borel function $\widetilde{\bsmall}$ with $v\mapsto\widetilde{\bsmall}(x,v)$ continuous for $\Leb{n}$-a.e.\ $x$,
and $\widetilde{\bsmall}(\cdot,v)=\bsmall(\cdot,v)$ $\Leb{n}$-a.e.\ for every $v\in\R$.

Only uniform continuity of $v\mapsto\bsmall_v$ on bounded intervals is needed in \eqref{f:dens},
Lemma~\ref{l:traces} and Proposition~\ref{fepsilon}. No Lipschitz bound in $v$ is required.
Moreover, under (b8) it is equivalent to require (b3) and (b5) only for $\Leb{1}$-a.e.\ $v\in\R$,
with the least upper bound in (b4) taken over such values of $v$.
Indeed, if $v_k\to v$ along such values, then $\bsmall_{v_k}\to\bsmall_v$ in $L^\infty$ by (b8),
so that $\Div_x\bsmall_{v_k}\to\Div_x\bsmall_v$ in the sense of distributions;
since $|\Div_x\bsmall_{v_k}|\leq\sigma$, by the lower semicontinuity of the total variation on open sets
we get $\bsmall_v\in\DM(\R^n)$ with $|\Div_x\bsmall_v|\leq\sigma$.
Moreover, the argument preceding this remark, with $v$ restricted to the values for which (b3) and (b5) hold,
shows that $\sigma\res(\R^n\setminus\mathcal N)\ll\Leb{n}$,
so that the singular part of $\sigma$ is concentrated on $\mathcal N$, which has finite $\H^{n-1}$ measure;
hence $\Div_x\bsmall_v$ has no Cantor part.
\end{remark}

We define the vector field
\begin{equation}\label{f:B}
	\B(x,v) := \int_0^v \bsmall(x,s)\, ds,
	\qquad x\in\R^n,\ v\in\R,
\end{equation}
so that
 \(\B(x,0) = 0\) for every \(x\in\R^n\).
By (b2), for \(\Leb{n}\)-a.e.\ \(x\in\R^n\)
we have \(\bsmall(x,v) = \partial_v \B(x,v)\) for every \(v\in\R\).
Moreover, by (b1),
\begin{equation}\label{f:LipB}
|\B(x,v)|\leq \|\bsmall\|_\infty |v| \qquad \text{for $\Leb{n}$-a.e.\ $x\in \R^n$ and every $v\in \R$}.
\end{equation}
The following properties of $\B$ are established in \cite[Lemma~3.1]{CD4},
where the property $\B_v\in\DM_{\rm loc}(\R^n)$ is proved under (b1)--(b4); under (b7) we have
$\B_v\in\DM(\R^n)$, since $|\Div_x\B_v|\leq|v|\,\sigma$.
\begin{lemma}\label{l:B}
	Assume (b1)--(b4) and (b7).
	For every \(v\in\R\), we have
	\(\B_v\in\DM(\R^n)\) and \(\Div_x\B_v \ll \sigma\).
	Let \(\F(\cdot, v)\) denote the Radon--Nikod\'ym derivative
	of \(\Div_x\B_v\) with respect to \(\sigma\), so that
	\(\Div_x\B_v= \F(\cdot,v) \, \sigma\).
	Then the densities can be chosen so that, for \(\sigma\)-a.e.\ $x\in\R^n$,
	\begin{equation}\label{f:estiv}
		|\F(x,v) - \F(x,s)| \leq |v-s|,
		\qquad
	\forall v,s\in\R.
	\end{equation}
\end{lemma}

\smallskip
\noindent\textit{Choice of representatives.}
For each $q\in\Q$, choose a Borel version $\F(\cdot,q)$ of the Radon--Nikod\'ym derivative
of $\Div_x\B_q$ with respect to $\sigma$ \cite[Theorem~1.28]{AFP}
(see also \cite[Corollary~5.11]{Maggi}). Outside a single Borel $\sigma$-null set,
$\F(x,0)=0$ and \eqref{f:estiv} holds for all rational pairs. Extend in $v$ by continuity there,
and set $\F(x,\cdot)=0$ on the exceptional set. This defines a jointly Borel function satisfying
\eqref{f:estiv} and $|\F(x,v)|\leq |v|$ everywhere. For each real $v$ it represents the required density,
by approximation with rational velocities and the bound
$|\Div_x(\B_v-\B_q)|\leq |v-q|\sigma$.
We then define the Borel function
\[
\f(x,v):=\lim_{h\to 0}\frac{\F(x,v+h)-\F(x,v)}{h}
\]
if this limit exists, and $\f(x,v):=0$ otherwise.
By \eqref{f:estiv}, $|\f|\leq 1$, and for $\sigma$-a.e.\ $x$ we have
\begin{equation}\label{f:F}
\F(x,v)=\int_0^v\f(x,s)\,ds\qquad\forall v\in\R .
\end{equation}
Moreover, by (b8), $(\B_{v+h}-\B_v)/h\to\bsmall_v$ in $L^\infty$ as $h\to0$, so that $\Div_x\bsmall_v$ is the weak-$*$ limit of
$(\Div_x\B_{v+h}-\Div_x\B_v)/h=h^{-1}(\F(\cdot,v+h)-\F(\cdot,v))\,\sigma$, whose densities are bounded by $1$.
By Fubini's theorem with respect to $\sigma\otimes\Leb{1}$, for $\Leb{1}$-a.e.\ $v$ these densities converge to $\f(\cdot,v)$ $\sigma$-a.e.,
and by dominated convergence we get, for $\Leb{1}$-a.e.\ $v\in\R$,
\begin{equation}\label{f:dens}
\Div_x\bsmall_v=\f(\cdot,v)\,\sigma .
\end{equation}
The identity \eqref{f:dens} is used only under integrals in $v$, so its validity for a.e.\ $v$ is sufficient.
When the measure $\Div_x\B(x,v)\big|_{v=\uh(t,x)}$ is evaluated at the representative $\uh$,
we use the jointly Borel, Lipschitz-in-$v$ representative $\F$ fixed above.
On $\mathcal N$, evaluations of the normal traces at such values of $v$ use the common representatives
provided by Proposition~\ref{p:lip} and Lemma~\ref{l:traces}.

One of the key properties of the fields considered here is that the composition $\vv(x) := \B(x,u(x))$, with
$u\in\BVL[\R^n]$, is itself a $\DM$ field (see  \cite[Lemma~3.7 and Theorem~4.3]{CD4}).
\begin{lemma}\label{l:divv}
	Let $\bsmall$
	satisfy assumptions $(b1)$--$(b4)$ and $(b7)$,
	and let \(\B\) be defined by \eqref{f:B}.
	For every $u\in \BVL[\R^n]$,
	the function
	\(
	\vv(x):=\B(x,u(x))
	\)
	belongs to $\DM(\R^n)$ and satisfies
	\begin{equation*}
		|\Div\vv|(K) \leq
		\|u\|_{L^\infty(\R^n)}\, \sigma(K) +
		\|\bsmall\|_\infty |Du|(K)
		\qquad \forall K\subset\R^n,\ K\ \text{compact}.
	\end{equation*}
\end{lemma}

We distinguish the divergence $\Div_x[\B(\cdot,u)]$ of the composite field
$x\mapsto\B(x,u(x))$ from the measure
$\Div_x\B(x,v)|_{v=\uh(x)}=\F(x,\uh(x))\,\sigma$,
obtained by taking the divergence at fixed $v$ and then evaluating its density at a Borel representative $\uh$.
We use the same convention for the entropy fluxes below.

\subsection{Normal traces of the flux}
\label{ss:traces}
Let \(\Sigma\subset\R^n\) be an oriented countably \(\H^{n-1}\)-rectifiable set.
By Lemma~\ref{l:B} (in its local form \cite[Lemma~3.1]{CD4} when (b7) is omitted)
and the results recalled in Section~\ref{sec:prelim}, for every \(v\in \R\)
the normal traces
\begin{equation}\label{f:beta}
	\beta^\pm(\cdot,v) := \Trace[\pm]{\B_v}{\Sigma},
	\qquad
	\gamma^\pm(\cdot,v):=\Trace[\pm]{\bsmall_v}{\Sigma}
\end{equation}
are well defined as elements of $L^\infty(\Sigma,\H^{n-1})$, and, by \eqref{f:trA},
\begin{equation}\label{mmm}
	\Div_x \B(\cdot,v) \res\Sigma =
	\left[\beta^{+}(\cdot,v)-\beta^{-}(\cdot,v)\right]\, {\mathcal H}^{n-1} \res\Sigma\,.
\end{equation}
The following result is proved in \cite[Lemma~3.3 and Proposition~3.4]{CD4}.
\begin{proposition}
\label{p:lip}
Assume (b1)--(b4).
There exist a subset \(\Sigma'\subseteq\Sigma\)
with \(\H^{n-1}(\Sigma\setminus\Sigma') = 0\),
and representatives of
\(\beta^{\pm}\)
(in the sense that, for every \(v\in \R\),
they agree with
\(\beta^{\pm}(\cdot,v)\) \(\H^{n-1}\)-a.e.\ in \(\Sigma\))
such that
\begin{equation*}
	|\beta^{\pm}(x,v)
	- \beta^{\pm}(x,s)|
	\leq \|\bsmall\|_\infty\, |v-s|
	\qquad
	\forall x\in\Sigma',\ v,s\in\R.
\end{equation*}
\end{proposition}
We use these representatives throughout.
The next lemma shows that, under (b8), the traces $\beta^\pm$ are of class $C^1$ with respect to $v$.

\begin{lemma}\label{l:traces}
Assume (b1)--(b4), (b7) and (b8).
There exist Borel functions $\gamma^\pm\colon\Sigma\times\R\to\R$ and a set $\Sigma''\subseteq\Sigma'$
with $\H^{n-1}(\Sigma\setminus\Sigma'')=0$ such that:
\begin{itemize}
\item[(i)] for every $v\in\R$, $\gamma^\pm(\cdot,v)=\Trace[\pm]{\bsmall_v}{\Sigma}$ $\H^{n-1}$-a.e.\ on $\Sigma$;
\item[(ii)] $|\gamma^\pm(x,v)|\leq\|\bsmall\|_\infty$ and
$|\gamma^\pm(x,v)-\gamma^\pm(x,w)|\leq\omega_M(|v-w|)$ for every $x\in\Sigma''$, $M>0$ and $v,w\in[-M,M]$;
\item[(iii)] $\beta^\pm(x,v)=\int_0^v\gamma^\pm(x,s)\,ds$ for every $x\in\Sigma''$ and $v\in\R$.
\end{itemize}
In particular, for every $x\in\Sigma''$ the maps $\beta^\pm(x,\cdot)$ are of class $C^1$, with $\partial_v\beta^\pm=\gamma^\pm$.
The same conclusions hold, with $\gamma^\pm(x,w)S'(w)$ in place of $\gamma^\pm(x,w)$\ and with constants and moduli of continuity depending also on $S'$,
for the normal traces of the fields $\int_0^v\bsmall(\cdot,w)S'(w)\,dw$, $S\in C^1(\R)$ with $S'$ bounded
(for a general $S\in C^1(\R)$, they hold for $v$ in bounded sets).
\end{lemma}

\begin{proof}
By the linearity of the normal traces and \eqref{f:infestrace}, for every $M>0$ and $v,w\in[-M,M]$ we have
\begin{equation}\label{f:trcont}
\|\Trace[\pm]{\bsmall_v}{\Sigma}-\Trace[\pm]{\bsmall_w}{\Sigma}\|_{L^\infty(\Sigma,\H^{n-1})}
\leq\|\bsmall_v-\bsmall_w\|_{\infty}\leq\omega_M(|v-w|).
\end{equation}
Fix Borel representatives $\gamma^\pm(\cdot,q)$ of $\Trace[\pm]{\bsmall_q}{\Sigma}$, $q\in\mathbb Q$.
By \eqref{f:trcont} there is a Borel $\H^{n-1}$-null set $Z\subset\Sigma$ such that, for every $x\in\Sigma\setminus Z$,
$|\gamma^\pm(x,q)|\leq\|\bsmall\|_\infty$ and
$|\gamma^\pm(x,q)-\gamma^\pm(x,q')|\leq\|\bsmall_q-\bsmall_{q'}\|_\infty\leq{}\omega_M(|q-q'|)$ for every $M>0$ and $q,q'\in\mathbb Q\cap[-M,M]$
(note that only countably many pairs $(q,q')$ are involved).
We extend $\gamma^\pm(x,\cdot)$ to $\R$ by uniform continuity for $x\in\Sigma\setminus Z$, and we set $\gamma^\pm=0$ on $Z\times\R$.
The resulting functions are Borel in $x$ and continuous in $v$, hence Borel on $\Sigma\times\R$, and satisfy (ii).
Given $v\in\R$ and $q_k\in\mathbb Q$ with $q_k\to v$, we have $\gamma^\pm(\cdot,q_k)\to\gamma^\pm(\cdot,v)$ pointwise on $\Sigma\setminus Z$,
while $\Trace[\pm]{\bsmall_{q_k}}{\Sigma}\to\Trace[\pm]{\bsmall_v}{\Sigma}$ in $L^\infty$ by \eqref{f:trcont}; this proves (i).

Let us prove (iii).
Let $\Sigma_i$, $N_i$, $\Omega_i$, $\Omega_i'$ be as in (R1)--(R3).
The construction above, performed on the $C^1$ hypersurface $\partial\Omega_i$, gives a Borel function
$g_i(x,s)$, continuous in $s$, with $g_i(\cdot,s)=\Tr(\bsmall_s,\partial\Omega_i)$ $\H^{n-1}$-a.e.\ on $\partial\Omega_i$ for every $s$.
For every $\varphi\in C^\infty_c(\R^n)$ and $v\in\R$, by \eqref{f:B}, \eqref{f:F}, \eqref{f:dens} and Fubini's theorem we have
\[
\begin{split}
\pscal{\Tr(\B_v,\partial\Omega_i)}{\varphi}
& =\int_{\Omega_i}\B_v\cdot\nabla\varphi\,dx+\int_{\Omega_i}\varphi\,\F(\cdot,v)\,d\sigma
\\ & =\int_0^v\left[\int_{\Omega_i}\bsmall_s\cdot\nabla\varphi\,dx+\int_{\Omega_i}\varphi\,\f(\cdot,s)\,d\sigma\right]ds
\\ & =\int_0^v\pscal{\Tr(\bsmall_s,\partial\Omega_i)}{\varphi}\,ds
\\ & =\int_{\partial\Omega_i}\varphi(x)\int_0^v g_i(x,s)\,ds\,d\H^{n-1}(x).
\end{split}
\]
Hence $\Tr(\B_v,\partial\Omega_i)=\int_0^v g_i(\cdot,s)\,ds$ $\H^{n-1}$-a.e.\ on $\partial\Omega_i$, for every $v\in\R$.
For each rational $s$, $g_i(\cdot,s)=\gamma^-(\cdot,s)$ $\H^{n-1}$-a.e.\ on $N_i$.
Thus there is an $\H^{n-1}$-null set $E_i\subset N_i$ such that, for every $x\in N_i\setminus E_i$,
the equality holds first for all rational $s$ and then, by continuity, for every real $s$.
After enlarging $E_i$ by a null set, we obtain
$\beta^-(x,v)=\int_0^v\gamma^-(x,s)\,ds$ for every $x\in N_i\setminus E_i$ and every rational $v$.
By Proposition~\ref{p:lip} and (ii), both sides are continuous in $v$, so the identity holds for all $v\in\R$.
The same argument with $\Omega'_i$ gives the claim for $\beta^+$, and (iii) follows from (R2) in Section~\ref{sec:prelim}.
The last statement is proved in the same way.
\end{proof}

\subsection{Tools from the pairing theory}
\label{ss:tools}
We collect here the results on $BV$ functions and divergence-measure fields
used in the sequel, stated in an open set $U\subseteq\R^N$.
For $g\in BV_{\rm loc}(U)\cap L^\infty_{\rm loc}(U)$ we denote by $g^*$ its precise representative.
Thus $g^*=\widetilde g$ outside the approximate discontinuity set $S_g$ and
$g^*=(g^++g^-)/2$ on the jump set $J_g$. We set $g^*=0$ on the $\H^{N-1}$-null set
$S_g\setminus J_g$ (see \cite[Theorem~3.78 and Corollary~3.80]{AFP}).

\begin{itemize}
\setlength\itemsep{4pt}
\item[(T1)] \emph{Chain rule for normal traces} \cite[Proposition~4.5]{CD4}.
Let $\bsmall$ satisfy (b1)--(b4) in $U$, let $u\in BV_{\rm loc}(U)\cap L^\infty_{\rm loc}(U)$, and let $\Sigma\subset U$
be an oriented countably $\H^{N-1}$-rectifiable set. Then
\[
\Trace[\pm]{\B(\cdot,u(\cdot))}{\Sigma}(x)=\beta^\pm(x,u^\pm(x))
\qquad\text{for $\H^{N-1}$-a.e.\ $x\in\Sigma$},
\]
where $\beta^\pm$ are the representatives of \eqref{f:beta} given by Proposition~\ref{p:lip} and $u^\pm$ are the traces of $u$ on $\Sigma$.
We take $u^\pm=\widetilde u$ outside $S_u$ and recall that $\H^{N-1}(S_u\setminus J_u)=0$.

\item[(T2)] \emph{Leibniz rule} \cite[Theorems~3.1 and 3.2]{ChenFrid}, \cite[Theorem~1.5]{Anz}, \cite[formula~(10) and Theorem~3.3(ii)]{CD3}.
Let $\boldsymbol\beta\in\DM(U)$ and $g\in BV_{\rm loc}(U)\cap L^\infty(U)$. Then $g\boldsymbol\beta\in\DM_{\rm loc}(U)$ and
\[
\Div(g\boldsymbol\beta)=g^*\,\Div\boldsymbol\beta+(\boldsymbol\beta,Dg),
\]
where the pairing $(\boldsymbol\beta,Dg)$ is a Radon measure in $U$ with $|(\boldsymbol\beta,Dg)|\leq\|\boldsymbol\beta\|_\infty|Dg|$
and $(\boldsymbol\beta,Dg)\res J_g=(g^+-g^-)\,\Trace[*]{\boldsymbol\beta}{J_g}\,\H^{N-1}\res J_g$, with the average trace defined in \eqref{f:trstar}.

\item[(T3)] \emph{Leibniz rule for the pairing} \cite[Proposition~4.11]{CD3}.
If $\boldsymbol\beta\in\DM(U)$ and $g,h\in BV_{\rm loc}(U)\cap L^\infty(U)$, then
\[
(\boldsymbol\beta,D(gh))=g^*(\boldsymbol\beta,Dh)+h^*(\boldsymbol\beta,Dg).
\]
Neither $g$ nor $h$ is required to have a fixed sign.
In particular, $(\boldsymbol\beta,D(g^2))=2g^*(\boldsymbol\beta,Dg)$.
\end{itemize}

\section{Formulation of the problem and weak solutions}
\label{s:formulation}

We return to \eqref{f:intro}, which we write as
\begin{equation}\label{f:scalar}
u_t +\Div_x[\B(\cdot,u)]=0\,,
\end{equation}
where
$\bsmall\colon\R^n\times\R\to\R^n$ satisfies assumptions (b1)--(b8), and \(\B\) is defined by \eqref{f:B}.

\begin{definition}\label{d:weak}
A function $u\colon(0,T)\times\R^n\to\R$ is a \emph{weak solution} of \eqref{f:scalar} if
\[
u\in C([0,T]; L^1(\R^n)) \cap L^{\infty}((0,T)\times \R^n)\cap L^1((0,T);BV(\R^n))
\]
and, for every $\phi\in C^\infty_c((0,T)\times\R^n)$,
\begin{equation}\label{f:weak}
\int_0^T\,dt\int_{\R^n}[\partial_t\phi(t,x)u(t,x)+\nabla_x\phi(t,x)\cdot\B(x,u(t,x))]\,dx=0.
\end{equation}
As in the introduction, the spatial $BV$ condition means that $u(t,\cdot)\in BV(\R^n)$ for a.e.\ $t$
and that the spatial total variation is integrable in time. Strong measurability in the $BV$ norm is not required.
\end{definition}

\begin{lemma} \label{le:uBV}
Let \(u\) be a weak solution of \eqref{f:scalar}. Then
\[
u\in BV((0,T)\times\R^n).
\]
\end{lemma}
\begin{proof}
Let $\varphi\in C^1_c((0,T)\times\R^n;\R^n)$. For a.e.\ $t$ we have
\[
 \int_{\R^n}\varphi(t,\cdot)\cdot dD_xu(t,\cdot)=-\int_{\R^n}u(t,x)\,\Div_x\varphi(t,x)\,dx .
\]
Both sides are measurable in $t$ and, in absolute value, bounded by $\|\varphi\|_\infty|Du(t,\cdot)|(\R^n)$.
Integrating in $t$, we see that the spatial derivatives of $u$ are finite measures in $(0,T)\times\R^n$,
with total variation at most $\int_0^T|Du(t,\cdot)|(\R^n)\,dt$.
By \eqref{f:weak}, $\partial_tu=-\Div_x[\B(\cdot,u)]$ in $\mathcal D'((0,T)\times\R^n)$, and by Lemma~\ref{l:divv}, applied for a.e.\ $t$ (letting $K\uparrow\R^n$),
\[
\big|\Div_x[\B(\cdot,u(t,\cdot))]\big|(\R^n)\leq\|u\|_\infty\,\sigma(\R^n)+\|\bsmall\|_\infty\,|Du(t,\cdot)|(\R^n),
\]
which is integrable in $t$ by (b7).
Here, for every $\phi\in C^\infty_c((0,T)\times\R^n)$, the map
\[
t\mapsto\int_{\R^n}\phi(t,\cdot)\,d\Div_x[\B(\cdot,u(t,\cdot))]=-\int_{\R^n}\nabla_x\phi(t,\cdot)\cdot\B(x,u(t,\cdot))\,dx
\]
is measurable, since $u\in C([0,T];L^1(\R^n))$.
Hence $u\in BV((0,T)\times\R^n)$ (see also \cite[Theorem~4.3.1]{Daf} for autonomous fluxes under a uniform spatial variation bound).
\end{proof}

\bigskip

Let $\Bh(z,v):=(v,\B(x,v))$, $z=(t,x)\in(0,T)\times\R^n$, $v\in\R$.
For every $v$ we regard $\Bh(\cdot,v)$ as a field in $\DM((0,T)\times\R^n)$ independent of $t$,
and we set $\alphab(z,v):=\partial_v\Bh(z,v)=(1,\bsmall(x,v))$.
Then, denoting by $\Div_{t,x}$ the divergence in $(0,T)\times\R^n$, we have $\Div_{t,x}\alphab(\cdot,v)=\Leb{1}_t\otimes\Div_x\bsmall(\cdot,v)$, and $\alphab$ satisfies assumptions (b1)--(b4) in $(0,T)\times\R^n$ (with $\R^{n+1}$ in place of $\R^n$), with
$\sigma$ replaced by $\sigma_{\alphab}:=\bigvee_{v\in\R}|\Div_{t,x}\alphab(\cdot,v)|\leq\Leb{1}_t\otimes\sigma$,
since $|\Leb{1}_t\otimes\Div_x\bsmall(\cdot,v)|=\Leb{1}_t\otimes|\Div_x\bsmall(\cdot,v)|\leq\Leb{1}_t\otimes\sigma$ for every $v\in\R$.

\begin{lemma}\label{l:divvt}
Let \(u\) be a weak solution of \eqref{f:scalar}. Then
the field \(\vv(z):=\Bh(z,u(z))=(u(t,x),\B(x,u(t,x)))\), $z=(t,x)$,
belongs to $\DM((0,T)\times\R^n)$, and $\Div_{t,x}\vv=0$.
\end{lemma}
\begin{proof}
By \eqref{f:LipB}, $|\vv(t,x)|\leq |u(t,x)|+\|\bsmall\|_\infty|u(t,x)|$, so that
$\vv\in L^\infty((0,T)\times\R^n,\R^{n+1})$.
Since $\vv=(u,\B(x,u))$, the weak formulation \eqref{f:weak} states exactly that
\[
\int_0^T\!\!\int_{\R^n}\nabla_{t,x}\phi\cdot\vv\,dx\,dt=0
\qquad\forall\phi\in C^\infty_c((0,T)\times\R^n),
\]
that is $\Div_{t,x}\vv=0$ in the sense of distributions.
\end{proof}

\begin{proposition}\label{tracceF}
For every $v\in \R$ the jump set  of \ $\Div_{t,x}\Bh(\cdot, v)$\  is contained in $(0,T)\times{\mathcal N}$ and,
if $(0,T)\times\mathcal N$ is oriented by the normal $(0,\nu_{\mathcal N})$,
$$
\Tr^{\pm}(\Bh(\cdot, v),(0,T)\times{\mathcal N})(t,x)=\Tr^{\pm}({\B}(\cdot, v),{\mathcal N})(x)
$$
for $\mathcal H^{n}$-a.e. $(t,x)$ in $(0,T)\times{\mathcal N}$ (i.e. for $\mathcal L^1$-a.e. $t\in (0,T)$ and for $\mathcal H^{n-1}$-a.e. $x$ in ${\mathcal N}$).
\end{proposition}
\begin{proof}
Let $\mu:=\Div_x\B(\cdot,v)$, so that $\Div_{t,x}\Bh(\cdot,v)=\Leb{1}_t\otimes\mu$,
since the first component of $\Bh(\cdot,v)$ is constant.
For every $(t,x)\in(0,T)\times\R^n$ and $r>0$ small we have
$(t-r/2,t+r/2)\times B_{r/2}(x)\subseteq B_r(t,x)\subseteq(t-r,t+r)\times B_r(x)$, hence
\[
r\,|\mu|(B_{r/2}(x))\leq |\Leb{1}_t\otimes\mu|(B_r(t,x))\leq 2r\,|\mu|(B_r(x)),
\]
so that the jump set of $\Div_{t,x}\Bh(\cdot,v)$ is $(0,T)\times\jump{\mu}$, where, as in \eqref{f:jump0},
\[
\jump{\mu}:=\Big\{x\in\R^n:\ \limsup_{r\to0+}\frac{|\mu|(B_r(x))}{r^{n-1}}>0\Big\}.
\]
Since $|\mu|=|\F(\cdot,v)|\,\sigma\leq|v|\,\sigma$ (recall that $|\F(x,v)|\leq|v|$, see after Lemma~\ref{l:B}),
we have $\jump{\mu}\subseteq\mathcal N$.

As for the traces, let $\Sigma_i$, $N_i$, $\Omega_i$, $\Omega'_i$ be as in (R1)--(R3), relative to $\mathcal N$.
For every $\phi\in C^\infty_c((0,T)\times\R^n)$, by Fubini's theorem we get
\[
\begin{split}
& \int_{(0,T)\times\Omega_i}\Bh(\cdot,v)\cdot\nabla_{t,x}\phi\,dx\,dt
+\int_{(0,T)\times\Omega_i}\phi\,d\Div_{t,x}\Bh(\cdot,v)
\\ & = \int_0^T\left[\int_{\Omega_i}\B(\cdot,v)\cdot\nabla_x\phi(t,\cdot)\,dx
+\int_{\Omega_i}\phi(t,\cdot)\,d\mu\right]dt
\\ & = \int_0^T\int_{\partial\Omega_i}\Tr(\B(\cdot,v),\partial\Omega_i)\,\phi(t,x)\,d\H^{n-1}(x)\,dt,
\end{split}
\]
where we used that $\int_0^T v\,\partial_t\phi\,dt=0$.
Since $\phi$ has compact support in $(0,T)\times\R^n$ and
$\H^n\res((0,T)\times\partial\Omega_i)=\Leb{1}\otimes\H^{n-1}\res\partial\Omega_i$,
this shows that the normal trace of $\Bh(\cdot,v)$ on $(0,T)\times\partial\Omega_i$
(with respect to the exterior normal $(0,\nu_{\Omega_i})$)
is $\Tr(\B(\cdot,v),\partial\Omega_i)(x)$.
Since the support of $\phi$ stays away from the time endpoints, only the lateral boundary matters,
by locality of normal traces \cite[Proposition~3.2]{ACM}.
The same holds for $\Omega'_i$, and the conclusion follows from the definition of
$\Tr^{\pm}$ in Section~\ref{sec:prelim}.
\end{proof}

The next example allows an arbitrary bounded Borel function of the normal coordinate in the tangential component of the flux.
If this function fails to be locally of bounded variation and $q_2\not\equiv0$, the resulting flux lies outside the class of \cite{CDD}.
\begin{example}\label{ex:flux}
Let $n=2$, let $h\colon\R\to\R$ be a bounded Borel function, let $H$ be the Heaviside function, let $\rho\in C^1_c(\R^2)$,
and let $q_1,q_2\in C_b(\R)$. Consider
\[
\bsmall(x,v):=\big(H(x_1)\,\rho(x)\,q_1(v),\ h(x_1)\,q_2(v)\big),\qquad x=(x_1,x_2)\in\R^2,\ v\in\R.
\]
For fixed $v$, the second component is independent of $x_2$. Hence
\[
\Div_x\bsmall(\cdot,v)=q_1(v)\left[\rho(0,x_2)\,\H^1\res\{x_1=0\}+H(x_1)\,\partial_{x_1}\rho(x)\,\Leb{2}\right],
\]
so that (b1)--(b8) hold, with $\sigma\leq\|q_1\|_\infty\big(|\rho|\,\H^1\res\{x_1=0\}+|\partial_{x_1}\rho|\,\Leb{2}\big)$
and $\mathcal N\subseteq\{x_1=0\}\cap\spt\rho$.
On the other hand, if $h\notin BV_{\rm loc}(\R)$ and $q_2(v)\neq 0$, then $\bsmall(\cdot,v)\notin BV_{\rm loc}(\R^2)$,
and $\B(\cdot,v)\notin BV_{\rm loc}(\R^2)$ whenever $\int_0^v q_2\neq 0$,
so that the assumptions of \cite{CDD} are not satisfied.
Moreover, assume that $h$ has no one-sided approximate limits at $0$, for instance $h(x_1)=\sign(\sin(1/x_1))$.
Here and below we assign the value zero to oscillatory expressions involving $1/s$ or $\log|s|$ at $s=0$.
If $q_2(v)\neq0$, then $\bsmall(\cdot,v)$ does not admit strong traces at any point of $\{x_1=0\}$.
Hence, if in addition $q_1$ and $\rho(0,\cdot)$ do not vanish identically, so that $\H^1(\mathcal N)>0$,
the assumptions of \cite[Theorem~5.5]{CD2} are not satisfied either.
\end{example}

\section{Good representatives and entropy solutions}\label{s:entropy}

The entropy inequality involves spatial divergences evaluated at the solution.
On the interface, this evaluation requires a choice of representative of $u$.

Let $u\in C([0,T]; L^1(\R^n)) \cap L^{\infty}((0,T)\times \R^n)\cap L^1((0,T);BV(\R^n))$
be such that $u\in BV((0,T)\times\R^n)$ (this is the case for weak solutions, by Lemma~\ref{le:uBV}).
\begin{definition}\label{d:good}
We say that a function $\uh:(0,T)\times\R^n\to\R$ is a {\it{good}} representative of $u$
if
\begin{itemize}
\item $\uh$ is a Borel function in $(0,T)\times \R^n$;
\item for every $t\in (0,T)$, $\uh(t,\cdot)=u(t,\cdot)$ $\Leb{n}$-a.e.\ in $\R^n$;
\item for a.e.\ $t\in (0,T)$,
\[
\min\{u^-(t,\cdot),u^+(t,\cdot)\}\leq\uh(t,\cdot)\leq \max\{u^-(t,\cdot),u^+(t,\cdot)\}
\qquad \H^{n-1}\text{-a.e.\ in }\R^n,
\]
where $u^\pm(t,\cdot)$ are the one-sided traces on $J_{u(t,\cdot)}$ and coincide with
$\widetilde u(t,\cdot)$ outside $S_{u(t,\cdot)}$. Their values on the $\H^{n-1}$-null set
$S_{u(t,\cdot)}\setminus J_{u(t,\cdot)}$ are immaterial.
\end{itemize}
\end{definition}
In particular, $\uh(t,\cdot)=\widetilde u(t,\cdot)$ $\H^{n-1}$-a.e.\ outside $J_{u(t,\cdot)}$, for a.e.\ $t$.
Good representatives exist: for instance, $(u^\wedge+u^\vee)/2$, where $u^\wedge\leq u^\vee$ are the approximate lower and upper limits
of $u(t,\cdot)$, is a Borel good representative (see Remark~\ref{r:CDD}(b)).
The condition is written in a symmetric form since on $\mathcal N$ we shall use
the one-sided traces $u^\pm$ defined with respect to the orientation of $\mathcal N$,
for which $u^+<u^-$ may occur (see Section~\ref{s:RH} and Lemma~\ref{l:slices}).

\begin{definition}[Convex entropy pair]
We say that $(S,\eeta)$ is a convex entropy pair
if $S\in C^2(\R)$ is a convex function,
and $\eeta = (\eta_1, \ldots, \eta_n)$ is defined by
\begin{equation}\label{f:eta1}
\eeta(x,v):=\int_{0}^{v}\bsmall(x,w)S'(w)dw\,.
\end{equation}
\end{definition}
Since we deal with bounded solutions, only the values of $S$ on $[-\|u\|_\infty,\|u\|_\infty]$ are relevant;
hence we can always assume that $S'$ is bounded, so that $\bsmall\,S'$ satisfies (b1)--(b8).

For each $v\in\R$ the flux in \eqref{f:eta1} belongs to $\DM(\R^n)$. By Fubini's theorem and \eqref{f:dens},
\[
\Div_x\eeta(\cdot,v)=\left(\int_0^v \f(x,w)S'(w)\,dw\right) \sigma\,.
\]
By \eqref{mmm} and Lemma~\ref{l:traces},
\[
\Div_x\eeta(\cdot,v)\res\mathcal N=\left(\int_0^v \big(\gamma^+(x,w)-\gamma^-(x,w)\big)S'(w)\,dw \right) \mathcal H^{n-1}\res \mathcal N\,,
\]
where $\gamma^\pm$ are the normal traces of $\bsmall(\cdot,w)$ on $\mathcal N$ given by Lemma~\ref{l:traces}.

\begin{definition}[Entropy solutions]\label{d:entrsol}
A weak solution $u$ of \eqref{f:scalar} in the sense of Definition~\ref{d:weak} is an entropy solution
if there exists a good representative $\uh$ of $u$ with $|\uh|\leq\|u\|_\infty$ everywhere
such that, for every convex entropy pair $(S,\eeta)$,
one has
\begin{equation}\label{f:distr}
\begin{split}
\partial_t S(u)&+\Div_x[\eeta(\cdot,u)]\\
&-\Div_x \eeta(x,v)\Big|_{v=\uh(t,x)}+S'(\uh)\Div_x \B(x,v)\Big|_{v=\uh(t,x)}\le 0
\end{split}
\end{equation}
in the sense of distributions.
\end{definition}

The same good representative $\uh$ must work for every convex entropy pair.
In \eqref{f:distr}, by  \(\Div_x \B(x,v)\big|_{v=\uh(t,x)}\)
we mean the measure whose action on a bounded Borel function \(\xi=\xi(t,x)\) is given by
\begin{equation}\label{def:misuraresto}
\begin{split}
& \int _0^T dt \int_{\R^n} \xi(t,x)\, \F(x,\uh(t,x)) \, d\sigma(x)
\\ & =
\int _0^T dt \int_{\R^n\setminus\mathcal N} \xi(t,x)\, \F(x,\uh(t,x)) \, d\sigma(x)
\\ & \quad + \int _0^T dt \int_{\mathcal  N} \xi(t,x)\Big[\Tr^+(\B(\cdot,v),\mathcal N)(x)-\Tr^-(\B(\cdot,v),\mathcal N)(x)\Big]_{v=\uh(t,x)}\, d\H^{n-1}(x),
\end{split}
\end{equation}
where we used \eqref{mmm} with $\Sigma=\mathcal N$.
To justify evaluation at $\uh$, write $\sigma\res\mathcal N=s\,(\H^{n-1}\res\mathcal N)$.
By \eqref{mmm}, outside a single $\H^{n-1}$-null subset of $\mathcal N$ we have
$\F(x,v)\,s(x)=\beta^+(x,v)-\beta^-(x,v)$ for every rational $v$.
Both sides are Lipschitz continuous in $v$ by \eqref{f:estiv} and Proposition~\ref{p:lip}.
Thus the identity holds at each such $x$ for every $v\in\R$, in particular for $v=\uh(t,x)$.
Note that in the last integral the normal traces are those of the fields $\B(\cdot,v)$,
$v$ fixed, evaluated at $v=\uh(t,x)$, and not the normal traces of the composite field
$x\mapsto\B(x,\uh(t,x))$.
The measure \( \Div_x \eeta(x,v)\big|_{v=\uh(t,x)}\) is defined in the same way,
with $\F(x,v)$ replaced by $\int_0^v \f(x,w)S'(w)\,dw$.

Our main result is the following contraction estimate.

\begin{theorem}\label{thm:uniquenessentropic}
Assume (b1)--(b8). Let $u_1$ and $u_2$ be entropy solutions of \eqref{f:scalar}. Then
\begin{equation}\label{eq:contrattivo}
\int_{\R^n}|u_1(t,x)-u_2(t,x)|\,dx\le \int_{\R^n}|u_1(0,x)-u_2(0,x)|\,dx
\qquad\forall t\in[0,T].
\end{equation}
In particular, solutions with the same initial datum coincide.
\end{theorem}

The solutions $u_1$ and $u_2$ may have different good representatives, and $u_j(0,\cdot)$ denotes the value at $t=0$
of $u_j\in C([0,T];L^1(\R^n))$.

\begin{remark}\label{rmk:commenti}
(a) Entropy solutions satisfy $u(t,\cdot)\in BV(\R^n)$ for a.e.\ $t$ by definition. $BV$ bounds are known for fluxes regular in $x$
\cite{CoMeRo,Kruz} and, in one space dimension, for some classes of discontinuous fluxes
\cite{ADGV,Gho}.
In several space dimensions, spatial $BV$ bounds may fail even for linear transport if the flux is not of bounded variation in $x$.
For instance, let $n=2$ and $\B(x,v)=(0,h(x_1))\,v$, with a bounded Borel function $h\in L^\infty(\R)\setminus BV_{\rm loc}(\R)$;
this flux satisfies (b1)--(b8) with $\sigma=0$, since $\Div_x(0,h(x_1))=\partial_{x_2}h(x_1)=0$.
Equation~\eqref{f:scalar} reduces to the transport equation $u_t+h(x_1)\,\partial_{x_2}u=0$,
whose solution with initial datum $u_0$ is $u(t,x)=u_0(x_1,x_2-t\,h(x_1))$.
If $h(x_1)=\sign(\sin(1/x_1))$ and $u_0$ is smooth, with compact support and $\partial_{x_2}u_0>0$
on a neighborhood of $\{x_1=0,\ |x_2|\leq1\}$, then, for small $t>0$, the function $x_1\mapsto u(t,x_1,x_2)$
jumps between $u_0(x_1,x_2-t)$ and $u_0(x_1,x_2+t)$ infinitely often near $x_1=0$, for every $|x_2|<1/2$.
The jumps have size bounded below by a positive multiple of $t$ by the mean value theorem.
The slicing theorem for $BV$ functions thus gives $u(t,\cdot)\notin BV_{\rm loc}(\R^2)$.

(b) Since the solutions are bounded, (b1)--(b8) are only needed for $v$ in a bounded interval (see \cite{ACDD} for a similar localization).
We expect that one can drop the global finiteness assumptions in (b3), (b6) and (b7),
retaining only the local finiteness of $\Div_x\bsmall(\cdot,v)$, $\H^{n-1}\res\mathcal N$ and $\sigma$, and obtain
$\int_{B_R(0)}|u_1-u_2|(t,x)\,dx\leq\int_{B_{R+Vt}(0)}|u_1-u_2|(0,x)\,dx$, with $V:=\|\bsmall\|_\infty$, but we do not pursue this here.
\end{remark}

\begin{example}\label{ex:stationary}
We construct a field $\bsmall$ with $\bsmall(\cdot,v)\notin BV_{\rm loc}(\R^2)$ for $v\neq0$,
and a stationary entropy solution $u$ that is not constant near a point where $\bsmall(\cdot,v)$ is not of bounded variation.
Hence the uniqueness class of Theorem~\ref{thm:uniquenessentropic} is not limited to solutions that are constant where the flux is irregular.
Let $n=2$, let $\zeta\in C^\infty_c((1,2))$ with $\zeta(3/2)\neq0$, let $k(s):=\int_0^s\sign(\sin(1/\tau))\,d\tau$
(so that $k$ is Lipschitz continuous and $k'\notin BV$ in any neighborhood of $0$), and set
\[
\ell(x):=\zeta(|x|)\,k(x_1),\qquad \Psi(x):=|x|+\epsilon_0\,\ell(x),
\]
with $\epsilon_0>0$ such that $\epsilon_0\|\nabla\ell\|_\infty\leq1/2$.
Then $\Psi\in W^{1,\infty}_{\rm loc}(\R^2)$, $\Psi(x)=|x|$ outside $\{1<|x|<2\}$, $|\nabla\Psi|\geq1/2$ a.e.\ in $\{1<|x|<2\}$,
and $\nabla\Psi\notin BV$ in any neighborhood of $(0,3/2)$: indeed, all the terms of
$\nabla\Psi=x/|x|+\epsilon_0\big[\zeta'(|x|)\,k(x_1)\,x/|x|+\zeta(|x|)\,k'(x_1)\,e_1\big]$ except $\epsilon_0\,\zeta(|x|)\,k'(x_1)\,e_1$
are Lipschitz continuous near $(0,3/2)$, and $\zeta(3/2)\neq0$, so that $\nabla\Psi\in BV$ near $(0,3/2)$ would imply $k'\in BV$ near $0$.
Let $q\in C_b(\R)$ with $q(v)\neq0$ for $v\neq0$, and
\[
\bsmall(x,v):=q(v)\,\nabla^\perp\Psi(x),\qquad \nabla^\perp\Psi:=(-\partial_{x_2}\Psi,\partial_{x_1}\Psi).
\]
We fix a bounded Borel representative of $\nabla^\perp\Psi$.
Since $\Div\nabla^\perp\Psi=0$ in the sense of distributions, $\Div_x\bsmall(\cdot,v)=0$ for every $v$,
so that (b1)--(b8) hold with $\sigma=0$ and $\mathcal N=\emptyset$, while $\bsmall(\cdot,v)\notin BV_{\rm loc}(\R^2)$ for $v\neq0$;
moreover, since $q$ is continuous and does not vanish on $(0,+\infty)$ and on $(-\infty,0)$, we have $Q(v):=\int_0^v q\neq0$ for $v\neq0$,
so that also $\B(\cdot,v)=Q(v)\,\nabla^\perp\Psi\notin BV_{\rm loc}(\R^2)$ for $v\neq0$.
Let $G\in C^1_c((1,2))$ with $G'(3/2)\neq0$, and let $u(t,x):=G(\Psi(x))$.
Then $u$ is Lipschitz continuous, independent of $t$, with support in $\{1\leq|x|\leq2\}$,
and it is not constant in any neighborhood of $(0,3/2)$, where the flux is not of bounded variation.
Choosing $K\in C^1(\R)$ with $K'=Q\circ G$, we have
$\B(x,u(x))=Q(G(\Psi(x)))\,\nabla^\perp\Psi(x)=\nabla^\perp(K\circ\Psi)(x)$, which is divergence-free, so that $u$ is a weak solution.
Similarly, $\eeta(x,u(x))=\nabla^\perp(K_S\circ\Psi)(x)$ with $K_S'(r)=\int_0^{G(r)}q\,S'$, and the last two terms in \eqref{f:distr}
vanish since $\sigma=0$; hence $u$ is an entropy solution, with $\uh=u$ and equality in \eqref{f:distr}.
By Theorem~\ref{thm:uniquenessentropic}, $u$ is the unique entropy solution with initial datum $G\circ\Psi$.
In this example $\mathcal N=\emptyset$. A jump part can be added by superposing the field of Example~\ref{ex:flux}
translated by $5e_1$, with $\spt\rho\subset\{|x|<1\}$ and $\spt h\subset(-1,1)$. The added field vanishes on $\{|x|\leq2\}$,
so that $u$ is still an entropy solution. Moreover, for $h(x_1)=\sign(\sin(1/x_1))\,\one_{(-1/2,1/2)}(x_1)$,
with $q_1$, $q_2$ and $\rho$ as at the end of Example~\ref{ex:flux}, the added field $\bsmall(\cdot,v)$
has no strong traces on the translated interface whenever $q_2(v)\ne0$.
The same holds for the resulting flux $\B(\cdot,v)$ whenever $\int_0^v q_2(w)\,dw\ne0$.
\end{example}

\begin{example}[A time-dependent solution crossing the interface]\label{ex:evolution}
Let $n=2$ and write $x=(s,y)$. Let $H=\one_{(0,+\infty)}$, let $\rho\in C^\infty_c(\R)$ with $0\leq\rho\leq1$ and $\rho=1$ on $[-2,2]$, and set
\[
 h(s):=\one_{\{0<|s|<1\}}\sign(\sin(1/s)),\qquad
 b(s,y):=\big(1+H(s)\rho(y),\,h(s)\big),\qquad \bsmall(x,v):=b(x),
\]
so that $\B(x,v)=v\,b(x)$. Then $\Div b=\rho(y)\,\H^1\res\{s=0\}=\sigma$ and $\mathcal N=\{0\}\times\{\rho>0\}$, so that (b1)--(b8) hold.
Let $(0,y_0)\in\mathcal N$. For small $r>0$ the rectangle $(0,r/2)\times(y_0-r/2,y_0+r/2)$ is contained in the right half of the ball $B_r(0,y_0)$.
Since $|h|=1$ a.e.\ near zero and $\int_0^rh\,ds=\int_{1/r}^{\infty}w^{-2}\sign(\sin w)\,dw=O(r^2)$,
the sets $\{h=1\}$ and $\{h=-1\}$ have the same area in this rectangle, up to $O(r^3)$.
The same holds on the left, since $h$ is odd.
Hence, for $v\neq0$, $\B(\cdot,v)$ is not of bounded variation near any point of $\mathcal N$ and has no strong traces on $\mathcal N$,
whereas its normal traces are $B^-(x,v)=v$ and $B^+(x,v)=(1+\rho(y))v$.
Let $a:=1+H$, let $U\in C^\infty_c((-T,0)\times(-1,1))$ be nonzero, and define
\[
 \tau(s):=\int_0^s\frac{d\xi}{a(\xi)},\qquad K(s):=\int_0^s\frac{h(\xi)}{a(\xi)}\,d\xi,\qquad
 u(t,s,y):=\frac{U\big(\tau(s)-t,\,y-K(s)\big)}{a(s)} .
\]
Since $|K|\leq1$, the support of $u(t,\cdot)$ is contained in a fixed compact subset of $\R\times(-2,2)$, where $\rho=1$.
On each side of $\{s=0\}$ the function $u$ is Lipschitz continuous, uniformly in $t$.
The change of variables $(s,y)\mapsto(\tau(s),y-K(s))$ has Jacobian $1/a(s)$, so that $\|u(t,\cdot)\|_{L^1}=\|U\|_{L^1}$ for every $t$,
and $u\in C([0,T];L^1(\R^2))$ by the continuity of translations.
Thus $u$ belongs to the class of Definition~\ref{d:weak}.
For $s\neq0$ the identities $a\tau'=1$ and $aK'=h$ give $u_t+b\cdot\nabla u=0$ a.e., and $\Div b=0$ there.
At $s=0$ we have $u^-=U(-t,y-K(0))=U(-t,y)$ and $u^+=u^-/2$, so that $B^-(x,u^-)=B^+(x,u^+)$ and $u$ is a weak solution.
Choose $\uh=u^+$ on $(0,T)\times\mathcal N$. There the left-hand side of \eqref{f:distr} has density
\[
 S(u^+)-S(u^-)+(u^--u^+)\,S'(u^+)\leq0
\]
with respect to $\H^2$, by the convexity of $S$, and it vanishes elsewhere.
Hence $u$ is an entropy solution. Its support lies in $\{s<0\}$ at $t=0$ and in $\{s>0\}$ at $t=T$.
Two profiles $U_1$, $U_2$ give $\|u_1(t,\cdot)-u_2(t,\cdot)\|_{L^1}=\|U_1-U_2\|_{L^1}$ for every $t$,
so that equality may hold in Theorem~\ref{thm:uniquenessentropic}.
\end{example}

\section[Rankine--Hugoniot and interface entropy conditions]{Rankine--Hugoniot conditions and the entropy condition on \texorpdfstring{$\mathcal N$}{N}}
\label{s:RH}

Let $u$ be a weak solution of \eqref{f:scalar},
and let $\Sigma$ be an oriented countably $\mathcal{H}^n$-rectifiable set in $(0,T)\times \R^n$, with normal $\nu$.
We denote by $u^+$ and $u^-$ the traces of $u\in BV((0,T)\times\R^n)$ on $\Sigma$
on the side towards which $\nu$ points and on the opposite side, respectively.

By Lemma~\ref{le:uBV} and Lemma~\ref{l:divvt}, the field $\vv(z):=\Bh(z,u(z))$, $z=(t,x)$,
belongs to $\DM((0,T)\times\R^n)$ and $\Div_{t,x}\vv=0$.
Hence $\Div_{t,x}\vv\res\Sigma=0$, and \eqref{f:trA}, together with the chain rule (T1) of Section~\ref{ss:tools},
applied in $(0,T)\times\R^n$ to the field $\alphab$ of Section~\ref{s:formulation},
gives the Rankine--Hugoniot condition
\begin{equation}\label{Rankin}
\Tr^+(\Bh(\cdot,v), \Sigma)\big|_{v=u^+} - \Tr^-(\Bh(\cdot,v), \Sigma)\big|_{v=u^-} = 0 \qquad \text{$\mathcal{H}^n$-a.e.\ on } \Sigma.
\end{equation}

Consider now $\Sigma=(0,T)\times \mathcal{N}$,
oriented by the space-time normal $\nu(t,x) = (0, \nu_{\mathcal N}(x))$, which has no temporal component.
By Proposition \ref{tracceF}, the normal traces of $\Bh(\cdot,v)$ on $(0,T)\times\mathcal N$
are the spatial normal traces of $\B(\cdot,v)$ on $\mathcal{N}$.
Since the representatives of Proposition~\ref{p:lip} are Lipschitz continuous in $v$, this identity holds for every $v\in\R$
outside a common $\H^n$-null set. Consequently, the relation \eqref{Rankin} simplifies to
\begin{equation}
\label{eq:RH21111111}
B^+(x,u^+) = B^-(x,u^-) \qquad\text{for } \mathcal{H}^{n}\text{-a.e. } (t,x)\in (0,T)\times \mathcal{N},
\end{equation}
where we have introduced the shorthand notation for the normal traces of the flux:
\begin{equation}\label{shortahand1}
B^{\pm}(x,v) := \Tr^\pm(\B(\cdot,v),\mathcal{N})(x), \qquad v\in \R,
\end{equation}
that is, $B^\pm=\beta^\pm$ for $\Sigma=\mathcal N$, so that $\partial_vB^\pm=\gamma^\pm$ (see Lemma~\ref{l:traces}).
Here $u^\pm$ are the one-sided traces with respect to the orientation of $\mathcal N$
(and not the approximate upper and lower limits), so that both $u^+\leq u^-$ and $u^-\leq u^+$ may occur.
The following lemma shows that these traces are also the one-sided traces of the time slices $u(t,\cdot)$.

\begin{lemma}\label{l:slices}
Let $u\in BV((0,T)\times\R^n)\cap L^1((0,T);BV(\R^n))\cap L^\infty((0,T)\times\R^n)$.
Then, for $\Leb{1}$-a.e.\ $t\in(0,T)$, the one-sided traces of $u(t,\cdot)$ on $\mathcal N$
(with respect to $\nu_{\mathcal N}$) coincide $\H^{n-1}$-a.e.\ on $\mathcal N$ with $u^\pm(t,\cdot)$,
the one-sided traces of $u$ on $(0,T)\times\mathcal N$ with respect to $(0,\nu_{\mathcal N})$.
\end{lemma}

\begin{proof}
Let $\Omega_i$, $\Omega_i'$ be as in (R1)--(R3), relative to $\mathcal N$.
For $\varphi\in C_c^1((0,T)\times\R^n;\R^n)$, Fubini's theorem and integration by parts on almost every time slice give
\[
 \langle D_xu,\varphi\rangle
 =-\int_0^T\!\int_{\R^n}u\,\Div_x\varphi\,dx\,dt
 =\int_0^T\!\int_{\R^n}\varphi(t,x)\cdot dD_xu(t,\cdot)(x)\,dt .
\]
The last integral is finite by the integrability of the spatial total variation.
Thus $D_xu(dt,dx)=dt\,D_xu(t,\cdot)(dx)$.
The Gauss--Green formulas for $u$ on $(0,T)\times\Omega_i$ and for $u(t,\cdot)$ on $\Omega_i$
\cite[Theorem~3.87 and (3.85)]{AFP},
tested with fields $(0,\varphi)$, $\varphi\in C^1_c((0,T)\times\R^n;\R^n)$, give
\[
 \int_0^T\!\int_{\partial\Omega_i}(\Tr u-\Tr u(t,\cdot))\,\varphi\cdot\nu_{\Omega_i}\,d\H^{n-1}dt=0 .
\]
Hence $\Tr u=\Tr u(t,\cdot)$
$\Leb{1}\otimes\H^{n-1}$-a.e.\ on $(0,T)\times\partial\Omega_i$.
Here a jointly measurable version of the slice trace is given by the limit of the averages of $u(t,\cdot)$
over $\Omega_i\cap B_{1/k}(x)$, with value zero where the limit fails to exist.
Indeed, each average is measurable by Fubini's theorem, and the trace theorem \cite[Theorem~3.87]{AFP} identifies the limit
for a.e.\ $t$ and $\H^{n-1}$-a.e.\ $x\in\partial\Omega_i$.
The same holds for $\Omega_i'$, and the claim follows from (R2) and the one-sided trace theorem \cite[Theorem~3.77]{AFP}.
\end{proof}

In particular, if $\uh$ is a good representative of $u$, then, for $\H^n$-a.e.\ $(t,x)\in(0,T)\times\mathcal N$,
$\uh(t,x)$ lies in the closed interval with endpoints $u^-(t,x)$ and $u^+(t,x)$.
In what follows we shall use the identification given by Lemma~\ref{l:slices} without further mention.

\subsection[Analysis of the interface entropy condition]{Analysis of the entropy condition on \texorpdfstring{$\mathcal N$}{N}}
\label{s:analysis}

Let $u$ be an entropy solution of \eqref{f:scalar}, with good representative $\uh$, and let $(S,\eeta)$ be a convex entropy pair.
Let us compute the restriction to $(0,T)\times\mathcal N$ of the measure in \eqref{f:distr}.
\begin{itemize}
\item The sum $\partial_t S(u)+\Div_x[\eeta(\cdot,u)]$ is the divergence of the space-time field $\boldsymbol{\mathcal A}(z,u(z))$,
where $\boldsymbol{\mathcal A}(z,v):=(S(v),\eeta(x,v))$ and $\partial_v\boldsymbol{\mathcal A}(z,v)=(S'(v),\bsmall(x,v)S'(v))$
satisfies (b1)--(b4) in $(0,T)\times\R^n$ (recall that $S'$ can be assumed bounded; the fact that $\boldsymbol{\mathcal A}(z,0)=(S(0),0)$
does not vanish is irrelevant, since a constant field has no normal jump).
By \eqref{f:trA}, (T1) and the argument of Proposition~\ref{tracceF} (applied to $\boldsymbol{\mathcal A}$ instead of $\Bh$),
its restriction to $(0,T)\times\mathcal N$ is $\big[\eta^+(x,u^+)-\eta^-(x,u^-)\big]\H^n\res((0,T)\times\mathcal N)$, where
\[
\eta^{\pm}(x, v) := \Tr^{\pm}(\eeta(\cdot,v),\mathcal N)(x)=\int_0^v\gamma^\pm(x,w)\,S'(w)\,dw
\]
by Lemma~\ref{l:traces}.
In particular, $\partial_tS(u)$ gives no contribution on $(0,T)\times\mathcal N$, since the normal $(0,\nu_{\mathcal N})$ has no time component.
\item By \eqref{def:misuraresto} and the analogous formula for $\eeta$, the restriction to $(0,T)\times\mathcal N$ of the remaining terms is
$\big[-\eta^+(x,\uh)+\eta^-(x,\uh)+S'(\uh)\big(B^+(x,\uh)-B^-(x,\uh)\big)\big]\H^n\res((0,T)\times\mathcal N)$.
\end{itemize}
Therefore \eqref{f:distr} implies that, at $\H^n$-a.e.\ point of $(0,T)\times\mathcal N$,
\begin{equation}
\label{f:EC}
\eta^+(x,u^+)-\eta^+(x,\uh)+B^+(x,\uh) S'(\uh) \leq
\eta^-(x,u^-)-\eta^-(x,\uh)+B^-(x,\uh) S'(\uh),
\end{equation}
where we suppress the dependence of $u^\pm$ and $\uh$ on $(t,x)$ and use \eqref{shortahand1}.
At points of approximate continuity we set $u^\pm=\widetilde u$.
Since $B^\pm(x,\cdot)$ is of class $C^1$ with derivative $\gamma^\pm(x,\cdot)$ (Lemma~\ref{l:traces}), an integration by parts shows that
\eqref{f:EC} is equivalent to
\begin{equation}\label{f:EC0.5}
B^+(x, u^+) S'(u^+) - \int_{\uh}^{u^+} B^+(x,v) S''(v)\, dv
 \le B^-(x, u^-) S'(u^-) - \int_{\uh}^{u^-} B^-(x,v) S''(v)\, dv\,.
\end{equation}
Let $c\in\R$, and let $S_k$ be convex $C^2$ functions with $S_k'\to\sign(\cdot-c)$ pointwise and $S_k''\rightharpoonup 2\delta_c$.
For this fixed $c$, \eqref{f:EC0.5} holds for all $k$ outside a single $\H^n$-null set.
By continuity of $B^\pm(x,\cdot)$, passing to the limit at points where $c\notin\{u^+,u^-,\uh\}$ gives
\begin{equation}\label{f:EC1}
\begin{split}
& B^+(x,u^+) \sign(u^+-c)  - 2\sign(u^+ - \uh) B^+(x,c) \one_{I(\uh,u^+)}(c)
\\ & \leq
B^-(x,u^-) \sign(u^--c)-2\sign(u^- - \uh) B^-(x,c) \one_{I(\uh,u^-)}(c),
\end{split}
\end{equation}
where $I(a,b)=(\min\{a,b\},\max\{a,b\})$.
Taking the union of the exceptional sets for rational $c$ gives an $\H^n$-null set $E$.
At every point of $((0,T)\times\mathcal N)\setminus E$, continuity in $c$ away from $\{u^+,u^-,\uh\}$
extends \eqref{f:EC1} to every real $c$ outside these three values.
Set $J=[\min\{u^-,u^+\},\max\{u^-,u^+\}]$. If $c\notin J$, then $\uh\in J$ implies that both indicators in \eqref{f:EC1} vanish,
and \eqref{f:EC1} follows from \eqref{eq:RH21111111}.
If $c\in I(u^-,u^+)\setminus\{\uh\}$, then $\sign(u^+-c)-\sign(u^--c)=2\sign(u^+-u^-)$ and $\sign(u^\pm-\uh)=\pm\sign(u^+-u^-)$ whenever $\uh\neq u^\pm$,
so that, by \eqref{eq:RH21111111}, \eqref{f:EC1} becomes
\begin{equation}\label{f:EC3}
\begin{split}
 \sign(u^+-u^-) B^+(u^+)
 \leq
\sign(u^+-u^-) \left[B^+(c) \one_{I(\uh,u^+)}(c)
+ B^-(c) \one_{I(\uh,u^-)}(c)\right],
\\ c\in I(u^-,u^+)\setminus\{\uh\},
\end{split}
\end{equation}
where we have dropped the dependence on $x$ in $B^\pm$.
On each nonempty interval $I(\uh,u^\pm)$ we extend the corresponding inequality in \eqref{f:EC3}
to both endpoints by continuity. If $\uh=u^\pm$, the inequality on the corresponding closed segment
reduces to equality at $c=u^\pm$.
We obtain the following inequalities, which we use in the proof of Theorem~\ref{uniqueness}.
\bigskip

Case 1: $u^+\leq \uh\leq u^-$.

\begin{equation} \label{Subcase1b(iii)}
(i)\quad u^+\leq \uh\leq c\leq u^-\quad \Rightarrow\quad B^-(c)\leq B^-(u^-)
\end{equation}
\begin{equation} \label{Subcase1b(iv)}
(ii)\quad u^+\leq c\leq \uh\leq u^-\quad \Rightarrow\quad B^+(c)\leq B^+(u^+)\,.
\end{equation}

\bigskip
Case 2: $u^-\leq \uh\leq u^+$.
\begin{equation} \label{Subcase2b(iii)}
(i)\quad u^-\leq \uh\leq c\leq u^+\quad \Rightarrow\quad B^+(u^+)\leq B^+(c)
\end{equation}
\begin{equation} \label{Subcase2b(iv)}
(ii)\quad u^-\leq c\leq \uh\leq u^+\quad \Rightarrow\quad B^-(u^-)\leq B^-(c)\,.
\end{equation}

\begin{proposition}\label{r:VV}
Let $u$ be a weak solution of \eqref{f:scalar} and let $\uh$ be a good representative of $u$.
At $\H^n$-a.e.\ point $(t,x)\in(0,T)\times\mathcal N$, \eqref{f:EC} holds for every convex entropy pair
if and only if \eqref{Subcase1b(iii)}--\eqref{Subcase2b(iv)} hold.
Together with \eqref{eq:RH21111111}, these are the conditions of \cite[Proposition~5.1(ii) and Definition~5.2]{AKR}
for the pair $(u^-,u^+)$, with left flux $B^-(x,\cdot)$, right flux $B^+(x,\cdot)$ and intermediate state $\uh(t,x)$.
Consequently, $(u^-,u^+)$ belongs to the vanishing-viscosity germ $\mathcal G_{VV}$ if and only if
there exists a value $a$ in the closed interval with endpoints $u^-$ and $u^+$
such that \eqref{f:EC}, with $\uh$ replaced by $a$, holds for every convex entropy pair.
\end{proposition}
\begin{proof}
The derivation of \eqref{Subcase1b(iii)}--\eqref{Subcase2b(iv)} from \eqref{f:EC} given above uses only \eqref{eq:RH21111111}
and the fact that $\uh$ lies between $u^-$ and $u^+$.
Hence it holds for weak solutions and, at a given point, for any value $a$ between $u^-$ and $u^+$ in place of $\uh$.
The same is true for the following proof of the converse. Set $q:=B^-(u^-)=B^+(u^+)$. By \eqref{f:EC0.5}, \eqref{f:EC} is equivalent to
\[
 \int_{\uh}^{u^+}[q-B^+(v)]\,S''(v)\,dv-\int_{\uh}^{u^-}[q-B^-(v)]\,S''(v)\,dv\leq0 .
\]
If $u^+\leq\uh\leq u^-$, then $B^+\leq q$ on $[u^+,\uh]$ and $B^-\leq q$ on $[\uh,u^-]$ by \eqref{Subcase1b(iii)}--\eqref{Subcase1b(iv)}.
If $u^-\leq\uh\leq u^+$, then $B^+\geq q$ on $[\uh,u^+]$ and $B^-\geq q$ on $[u^-,\uh]$ by \eqref{Subcase2b(iii)}--\eqref{Subcase2b(iv)}.
In both cases neither term is positive.
\end{proof}

The choice of the good representative $\uh$ affects \eqref{f:distr} only on $(0,T)\times\mathcal N$.
We do not claim that vanishing-viscosity approximations converge in the present setting.

\begin{remark}[Comparison with adapted entropies]\label{r:adapted}
Consider the one-dimensional example of \cite[Section~5]{AP}, shifted by $1/2$ in the state variable
and modified outside the range of the solution. Set
\[
 G(s)=\begin{cases}s^2/2& |s|\leq1,\\ |s|-1/2& |s|>1,\end{cases}
 \qquad B^\pm(v)=G(v\pm1/2)-1/8.
\]
Use $B^-$ for $x<0$ and $B^+$ for $x>0$, with normal $+1$ at the origin.
Both fluxes vanish at zero. Their derivatives are bounded and Lipschitz, and
$|\Div_x\bsmall(\cdot,v)|\leq2\delta_0$, so (b1)--(b8) hold.
For zero initial data the zero solution satisfies \eqref{f:distr} with equality.
On the other hand, the shifted solution of \cite[(5.7)]{AP} is
\[
 w(t,x)=\begin{cases}
 0 & |x|\ge t/2,\\
 x/t+1/2 & -t/2<x<0,\\
 x/t-1/2 & 0<x<t/2.
 \end{cases}
\]
The value at $x=0$ is immaterial for the adapted solution.
The spatial total variation of $w$ is two at each positive time, and $w$ is continuous in $L^1$
with zero initial trace. It satisfies the adapted entropy inequalities.
Indeed, on each half-line it is a continuous rarefaction for the indicated flux.
For any $s\in\R$ the stationary comparison states $s+1/2$ on the left and $s-1/2$ on the right
have common flux $G(s)-1/8$. The two traces of $w$ have common flux $-1/8$,
and the differences from the corresponding comparison states both equal $-s$.
Thus the adapted entropy fluxes agree at the interface.
In contrast, for $(w^-,w^+)=(1/2,-1/2)$, \eqref{Subcase1b(iii)} forces $\widehat w=1/2$
and \eqref{Subcase1b(iv)} forces $\widehat w=-1/2$, since each flux has a unique minimizer.
Thus no choice of the interface representative makes $w$ an entropy solution in the sense of Definition~\ref{d:entrsol}.
The zero solution, which is the one selected here, also solves the viscous equation $u_t+\partial_x[\B(x,u)]=\varepsilon u_{xx}$
with zero initial datum for every $\varepsilon>0$, since $\B(x,0)=0$.
\end{remark}

\section{Kinetic formulation}
\label{s:kinetic}
Let us define the function $\chi\colon\R^2\to\R$,
\begin{equation}\label{defchi}
\chi(v,u):=
\begin{cases}
1
&\text{if $v<u$},\\
1/2
&\text{if $v=u$},\\
0
&\text{if $u<v$}.
\end{cases}
\end{equation}

Assume (b1)--(b8) and set
\[
a_{n+1}(\cdot,v) :=-\Div_x{\B}(\cdot,v) = -\F(\cdot,v)\,\sigma\,.
\]
We remark that, for every $v\in\R$, $\bsmall(\cdot,v)$ is a bounded Borel function, while $a_{n+1}(\cdot,v)$ is a Radon measure;
moreover, since $|\F(x,v)|\leq|v|$ by \eqref{f:estiv} and $\F(x,0)=0$, by (b7) we have
\begin{equation}\label{compact}
\sup_{|v|\leq M}|a_{n+1}(\cdot,v)|(\R^n)\le M\,\sigma(\R^n)<+\infty
\qquad\forall M>0\,.
\end{equation}
By \eqref{compact} and the boundedness of $\bsmall$, the following formula defines a locally finite vector-valued Radon measure $\a$ on $\R^n\times\R$.
\[
 d\a(x,v)=\big(\bsmall(x,v)\,dx\,dv,\,-\F(x,v)\,d\sigma(x)\,dv\big).
\]
Its first $n$ components need not have finite total mass. By \eqref{f:F} and \eqref{f:dens},
in the sense of distributions on $\R^n\times\R$ we have
\(
\Div_{x,v}\a=\Div_x\bsmall-\partial_v\Div_x\B=0.
\)

\begin{definition}[Kinetic solutions]
\label{d:kinetic}
A weak solution $u$ of \eqref{f:scalar} is a kinetic solution if there exist
a good representative $\uh$ of $u$ in the sense of Definition~\ref{d:good}, with $|\uh|\leq\|u\|_\infty$ everywhere,
and a finite nonnegative Radon measure $m$ on $(0,T)\times\R^n\times\R$ such that
\begin{equation}\label{f:kin}
\partial_t \chi(v,\uh(t,x))+\Div_{x,v}[\a(x,v)\chi(v,\uh(t,x))]
=\partial_v m
\end{equation}
in the sense of distributions.
\end{definition}

Given a kinetic solution $u$ with good representative $\uh$, we define the kinetic function
\[
f(t,x,v):=\chi(v,\uh(t,x)),\qquad t\in(0,T),\ x\in\R^n,\ v\in\R.
\]
Although $f(t)$ need not belong to $L^1(\R^{n+1})$, for every $s,t\in(0,T)$ we have $f(t)-f(s)\in L^1(\R^{n+1})$ with
\[
\int_{\R^{n+1}}|f(t,x,v)-f(s,x,v)|\,dx\,dv
=\|u(t,\cdot)-u(s,\cdot)\|_{L^1(\R^n)}.
\]
Hence the map $t\mapsto f(t)$ is continuous with values in $L^1_{\rm loc}(\R^{n+1})$, and it extends by continuity to $[0,T]$, with
\[
f(0,x,v):=\chi(v,u(0,x)),\qquad f(T,x,v):=\chi(v,u(T,x)).
\]

The next theorem relates Definitions~\ref{d:entrsol} and~\ref{d:kinetic}.
\begin{theorem}\label{equivalence}
Let
\[
u\in C([0,T]; L^1(\R^n)) \cap L^{\infty}((0,T)\times \R^n)\cap L^1((0,T);BV(\R^n)).
\]
Then $u$ is an entropy solution to \eqref{f:scalar} with good representative $\uh$ if and only if it is a kinetic solution to \eqref{f:scalar}
with the same good representative $\uh$. For this fixed representative, $m$ is unique and is given by \eqref{eq:822222}.
\end{theorem}

\begin{proof}
We follow the proof of \cite[Theorem~3.9]{CDD} and detail the steps that require a different argument here.

\medskip
\noindent
{\it Step 1}. Let \(u\) be a kinetic solution and let  \(S\in C_c^\infty(\R)\).
We test \eqref{f:kin} with $\phi(t)\varphi(x)S'(v)$ and treat the first $n$ components as in \cite[Theorem~3.9]{CDD}.
It remains to evaluate the term involving $a_{n+1}(\cdot,v)=-\F(\cdot,v)\,\sigma$.
By \eqref{f:F} and \eqref{f:estiv}, for $\sigma$-a.e.\ $x$ the map $v\mapsto\F(x,v)$ is Lipschitz continuous
with derivative $\f(x,v)$ for a.e.\ $v\in\R$, so that an integration by parts gives
\begin{equation}\label{eq:5}
\int_{\R}S''(v) \chi(v,\uh(t,x))\, \F(x,v)\,  dv
=
S'(\uh(t,x))\,\F(x,\uh(t,x))- \int_{-\infty}^{\uh(t,x)}S'(v)\, \f(x,v)\,dv\,.
\end{equation}
By \eqref{def:misuraresto} and Fubini's theorem, the right-hand side of \eqref{eq:5}, integrated with respect to $\sigma$,
represents the measure
\(
S'(\uh)\Div_x \B(x,v)\big|_{v=\uh}-\Div_x \overline\eeta(x,v)\big|_{v=\uh},
\)
where
\[
\overline{\eeta}(x,v) := \int_{-\infty}^{v} S'(w)\, \bsmall(x,w)\, dw
\]
differs from $\eeta$ by a function of $x$ only.
More precisely,
\[
\overline{\eeta}(x,v)-\eeta(x,v)
=c(x):=\int_{-\infty}^{0}S'(w)\bsmall(x,w)\,dw,
\]
which is independent of $v$. Hence its divergence cancels in the difference
$\Div_x[\overline{\eeta}(\cdot,u)]-\Div_x\overline{\eeta}(x,v)\big|_{v=\uh}$.
More explicitly, the density of $\Div_x\overline{\eeta}(\cdot,v)$ with respect to $\sigma$ is
\[
 \overline F_S(x,v):=\int_{-\infty}^v S'(w)\,\f(x,w)\,dw .
\]
This Borel representative is continuous in $v$, so we evaluate it at $v=\uh(t,x)$ as in \eqref{def:misuraresto}.
On $\mathcal N$ the corresponding density with respect to $\H^{n-1}\res\mathcal N$ is
$\int_{-\infty}^v S'(w)(\gamma^+(x,w)-\gamma^-(x,w))\,dw$
by Lemma~\ref{l:traces}. As in \eqref{def:misuraresto}, the latter density equals $s(x)\overline F_S(x,v)$
outside a common $\H^{n-1}$-null subset of $\mathcal N$, first for rational $v$ and then, by continuity, for all $v$.
We thus obtain, for every $S\in C_c^{\infty}(\R)$,
\begin{equation}\label{eq:7}
\begin{split}
\partial_t S(u)&+\Div_x[\eeta(\cdot,u)]\\
&-\Div_x \eeta(x,v)\Big|_{v=\uh}+S'(\hat u)\Div_x \B(x,v)\Big|_{v=\uh}=-\int S''(w) dm(\cdot,\cdot, w)
\end{split}
\end{equation}
in the sense of distributions. Approximating each $S\in C^2_c(\R)$ in $C^2$ by smooth functions
supported in a common compact interval gives \eqref{eq:7} for $S$ as well.
Indeed, the entropy fluxes and the frozen densities converge uniformly on the relevant range,
and the right-hand side converges since $m$ is finite.

Moreover, $\spt m\subseteq[0,T]\times\R^n\times[-\|u\|_\infty,\|u\|_\infty]$.
Indeed, $\chi(v,\uh(t,x))$ is constant on each of the two regions $v>\|u\|_\infty$ and $v<-\|u\|_\infty$,
with values $0$ and $1$, respectively. Since $\Div_{x,v}\a=0$, \eqref{f:kin} gives $\partial_vm=0$ there.
On each region $m$ is therefore a product of a space-time measure and Lebesgue measure in $v$.
Both products vanish because $m$ has finite mass.

Now let $(S,\eeta)$ be a convex entropy pair, and let $\widetilde S\in C^2_c(\R)$ with $\widetilde S=S$ on $[-\|u\|_\infty-1,\|u\|_\infty+1]$.
The left-hand side of \eqref{eq:7} only involves the values of $S$ and $S'$ on $[-\|u\|_\infty,\|u\|_\infty]$, hence it is the same for $S$ and $\widetilde S$,
while, by the support property of $m$ and the convexity of $S$, the right-hand side equals $-\int S''(w)\,dm(\cdot,\cdot,w)\leq0$.
Hence $u$ satisfies \eqref{f:distr}, i.e.\ it is an entropy solution
(see also \cite[Theorem~3.9]{CDD} and the second step of the proof of Theorem~3 in \cite{Dal}).

\medskip
\noindent
{\it Step 2}. Let $u$ be an entropy solution of \eqref{f:scalar} with good representative $\uh$. Define the distribution
\begin{equation}\label{eq:822222}
\begin{split}
m(t,x,v)&:=-\partial_t \int_v^{+\infty} \chi(w,u(t,x))dw\\
&- \Div_x\left\{ \int_v^{+\infty} \bsmall(x,w) \chi(w,u(t,x))dw \right\}+a_{n+1}(x,v)\chi(v,\uh(t,x)),
\end{split}
\end{equation}
so that \eqref{f:kin} is satisfied.
For $v>\|u\|_\infty$ all the terms in \eqref{eq:822222} vanish,
while for $v<-\|u\|_\infty$ we have
\(
m=-\partial_t u-\Div_x[\B(\cdot,u)]+\Div_x\B(x,v)+a_{n+1}(x,v)=0
\).
Hence \(\spt m\subset [0,T]\times\R^n\times  [-\|u\|_{\infty},\|u\|_{\infty}]\).
Repeating the computation of Step~1 yields \eqref{eq:7} for $S\in C_c^\infty(\R)$,
with the right-hand side understood in the distributional sense.
Write $M=\|u\|_\infty$. Given $0\leq\psi\in C_c^\infty(\R)$, integrate twice to obtain a smooth
convex function $S$ with $S''=\psi$ on $\R$. Multiply $S$ by a smooth compactly supported cutoff
equal to one on a neighborhood of $[-M,M]$, and denote the result by $\widetilde S$.
The left-hand side of \eqref{eq:7} for $\widetilde S$ agrees with that of \eqref{f:distr} for $S$.
Since $\widetilde S''=\psi$ near the velocity support of $m$, it follows that
\[
 \langle m,\phi\otimes\psi\rangle\geq0\qquad
 \text{for every }0\leq\phi\in C_c^\infty((0,T)\times\R^n).
\]
Convolving $m$ with the product of nonnegative mollifiers in $(t,x)$ and $v$ gives nonnegative
functions on each interior compact set for sufficiently small radii. Passing to the distributional
limit proves positivity on every nonnegative test function. Hence $m$ is a positive Radon measure.

To bound the mass of $m$, choose $S\in C^\infty_c(\R)$ with $S(v)=v^2/2$ on a neighborhood of $[-M,M]$, and test \eqref{eq:7} with
$\tau_\delta(t)\kappa(x/R)$, where $\kappa\in C^\infty_c(\R^n)$, $0\leq\kappa\leq1$, $\kappa=1$ on $B_1(0)$, and
$\tau_\delta\in C^\infty_c((0,T))$, $0\leq\tau_\delta\leq1$, is nondecreasing on $(0,\delta)$, equal to $1$ on $[\delta,T-\delta]$ and nonincreasing on $(T-\delta,T)$.
Since $S''=1$ near the velocity support of $m$, the right-hand side becomes $-\int\tau_\delta(t)\kappa(x/R)\,dm$.
Since $\|u(t)^2-u(s)^2\|_{L^1}\leq2M\|u(t)-u(s)\|_{L^1}$, as $\delta\to0$ the contribution of the time derivative to $\int\tau_\delta(t)\kappa(x/R)\,dm$
converges to $\frac12\int_{\R^n}\kappa(x/R)\,[u(0,x)^2-u(T,x)^2]\,dx$.
The contribution of the flux term is bounded by $\frac{1}{2R}\|\nabla\kappa\|_\infty\|\bsmall\|_\infty\|u\|_{L^2((0,T)\times\R^n)}^2$.
For the frozen terms, an integration by parts in $w$ gives
\[
 \Big|\uh\,\F(x,\uh)-\int_0^{\uh}w\,\f(x,w)\,dw\Big|=\Big|\int_0^{\uh}\F(x,w)\,dw\Big|\leq\frac{\uh^2}{2}.
\]
Letting $R\to\infty$, Fatou's lemma yields
\[
 \int_{(0,T)\times \R^{n}\times \R} dm(t,x,v)\le \frac12\int_{\R^n}|u(0,x)|^2\,dx+\frac12\,T\,\|u\|_\infty^2\,\sigma(\R^n)<+\infty\,.
\]
Finally, if $m$ and $m'$ are finite measures satisfying \eqref{f:kin} with the same $\uh$, then
$\partial_v(m-m')=0$. Hence $m-m'=\mu\otimes\Leb{1}_v$ and $\mu=0$ by finiteness.
Thus \eqref{eq:822222} gives the unique kinetic measure for this representative.
\end{proof}

Set $Z:=(0,T)\times\R^n$ and $z:=(t,x)$.
The following lemma describes the velocity slices of the kinetic measure.

\begin{lemma}[Velocity slices of the kinetic measure]\label{l:mv}
Let $u$ be an entropy solution of \eqref{f:scalar} with good representative $\uh$, and let $m$ be the measure in \eqref{eq:822222}.
Set $\lambda:=dt\otimes\sigma$, $M:=\|u\|_\infty$ and $\Lambda:=\|\alphab\|_\infty|D_{t,x}u|+3M\lambda$. For $v\in\R$ define
\begin{equation*}
 m_v:=-\Div_{t,x}\big[\Bh(\cdot,\max\{u,v\})-\Bh(\cdot,v)\big]
       -\F(\cdot,v)\chi(v,\uh)\,\lambda .
\end{equation*}
Then $|m_v|\leq\Lambda$ for $|v|\leq M$ and $m_v=0$ for $|v|>M$.
Moreover, $v\mapsto m_v$ is weak-$*$ measurable, $m_v\geq0$ for a.e.\ $v$, and
\[
 m(dz,dv)=m_v(dz)\,dv .
\]
If $E\subset Z$ is an $\H^n$-null Borel set, then $\Lambda(E)=0$ and $m(E\times\R)=0$.
\end{lemma}

\begin{proof}
The field in brackets is $\int_v^\infty\alphab(\cdot,w)\chi(w,u)\,dw$.
Let $|v|\leq M$. We apply, locally in space-time, the estimates of \cite[Theorem~4.3, (28)--(29)]{CD4} to the function $\max\{u,v\}$.
Since $\sigma_{\alphab}\leq\lambda$ and $|D_{t,x}\max\{u,v\}|\leq |D_{t,x}u|$, we obtain
\[
 \big|\Div_{t,x}\big[\Bh(\cdot,\max\{u,v\})\big]\big|\leq\|\alphab\|_\infty|D_{t,x}u|+M\lambda .
\]
Each of the other two terms is bounded by $M\lambda$, hence $|m_v|\leq\Lambda$.
For $|v|>M$ we have $m_v=0$ by the argument following \eqref{eq:822222}.

Testing against smooth compactly supported functions of $z$ shows that $v\mapsto m_v$ is weak-$*$ measurable,
by uniform approximation of continuous compactly supported tests and the bound above.
Fubini's theorem in \eqref{eq:822222} therefore gives $m(dz,dv)=m_v(dz)\,dv$.
Testing first against a countable dense family of nonnegative continuous functions on a compact exhaustion of $Z$
and using $m\geq0$ gives $m_v\geq0$ for a.e.\ $v$.

Let now $E\subset Z$ be an $\H^n$-null Borel set. Then $|D_{t,x}u|(E)=0$, since $u\in BV(Z)$. For $\lambda$, observe first that
$\sigma=\bigvee_{q\in\Q}|\Div_x\bsmall_q|$ by (b8) and the limiting argument of Remark~\ref{r:b8}.
For each rational $q$ the measure $dt\otimes|\Div_x\bsmall_q|=|\Div_{t,x}\alphab(\cdot,q)|$
vanishes on $E$ by Proposition~\ref{p:basicVF}(i).
Thus, for a.e.\ $t$, the section $E_t$ is null for all the rational measures
simultaneously, hence $\sigma(E_t)=0$ by the partition formula in Section~\ref{s:ipo}.
It follows that $\lambda(E)=0$, so that $\Lambda(E)=0$ and $m(E\times\R)=0$.
\end{proof}

By the last statement, space-time traces and precise representatives, which are defined $\H^n$-a.e.\ in $Z$,
can be integrated against $m$.

\begin{remark}\label{r:normalization}
The construction in \cite[(48)]{CDD} uses $\int_0^v$ in place of $-\int_v^{+\infty}$ in \eqref{eq:822222}.
In our setting $\B(x,0)=0$, and subtraction of the two formulas gives
\[
 m_{\rm old}-m
 =\big(\partial_tu^\oplus+\Div_x[\B(\cdot,u^\oplus)]\big)\otimes dv,
 \qquad u^\oplus=\max\{u,0\}.
\]
The space-time factor is nonpositive by \eqref{f:distr}, approximating the positive part by smooth
convex entropies. Indeed, the entropy flux converges to $\B(x,u^\oplus)$, and the two frozen terms
cancel in the limit, including at $\uh=0$ since $\F(x,0)=0$.
The two constructions coincide for nonnegative solutions, as considered in \cite[Section~5.2]{CD2}.
For a general flux $\A$ in \cite{CDD}, the primitive in the difference is
$\A(x,u^\oplus)-\A(x,0)$, so for $u\geq0$ the space-time factor is $-\Div_x\A(\cdot,0)$.

To see that the factor can be nonzero even for normalized fluxes, let $n=1$,
$\B(x,v)=\rho(x)G(v)$ with $\rho,G\in C_c^\infty(\R)$, $\rho=1$ on $[-3,3]$,
$G(v)=v^2/2$ on $[-1,1]$, and take $u_0=\one_{(-2,0)}-\one_{(0,2)}$.
These fluxes satisfy both (b1)--(b8) and (H1)--(H7) of Appendix~\ref{app:CDD}.
For $0<t<1$ the Burgers rarefactions issuing from $-2$ and $2$ and the stationary shock from $1$ to $-1$ at zero
give an entropy solution in the stated class. Indeed, the solution is zero outside $[-2,2]$,
and on its support the flux coincides with the Burgers flux throughout the range of the solution.
Near zero the space-time factor equals $-\tfrac12\,dt\otimes\delta_0$.
For normalized fluxes, a nonzero space-time factor is nonpositive and has a nonzero negative part.
Since $m$ has bounded velocity support, $m_{\rm old}$ then has infinite total variation,
fails to be nonnegative and has unbounded velocity support.
Formula \eqref{eq:822222} corrects the construction in the proof of \cite[Theorem~3.9]{CDD}.
It leaves the finite-measure definition unchanged and modifies the interface computation in the proof of
\cite[Proposition~5.3]{CDD} as detailed in Appendix~\ref{app:W}.
In conclusion, for fluxes with $\A(\cdot,0)=0$, the statements of \cite[Theorems~3.5 and~3.9]{CDD} hold with this corrected construction
(for the equivalence, note that the proof of Theorem~\ref{equivalence} only uses that $\uh$ is a Borel representative of $u$ with $|\uh|\leq\|u\|_\infty$).
The interaction density $W$ in \cite[Proposition~5.3]{CDD} is also unchanged, and it coincides with \eqref{57bis} for $B^\pm=\A^\pm\cdot\nu_{\mathcal N}$.
\end{remark}

\section{Velocity regularization and interface terms}\label{s:prelim}
We regularize the kinetic equation in velocity, estimate the resulting commutator
and derive an equation for the square of the regularized kinetic function.
The last step identifies the interface contribution used in Section~\ref{s:uniqueness}.

\subsection{Commutator estimates}\label{ss:comm}
Let $u$ be an entropy solution with good representative $\uh$, and let $f(t,x,v)=\chi(v,\uh(t,x))$.
Choose an even, nonnegative function $\varphi\in C^\infty_c(\R)$ with
$\spt\varphi\subset[-1/2,1/2]$ and $\int_\R\varphi(w)\,dw=1$. Let
\[
\varphi_\epsilon(v)=\frac 1 \epsilon \varphi\left(\frac{v}{\epsilon}\right)
\]
denote the standard family of
mollifiers. We set
\[
\fe(t,x,v):=(f(t,x,\cdot)\ast\varphi_\epsilon)(v)
=\big(\chi(\cdot,\uh(t,x))\ast\varphi_\epsilon\big)(v).
\]

\begin{proposition}\label{fepsilon}
The regularization $\fe$ satisfies
\begin{equation}\label{feps}
\partial_t \fe(t,x,v)+
\Div_{x,v}[\a(x,v)\fe(t,x,v)]
=\partial_v m_\epsilon+r_\epsilon\,,
\end{equation}
where $m_\epsilon=m*_v\varphi_\epsilon$ denotes convolution in the velocity variable, i.e.,
for every bounded Borel test function $G$,
\[
 \int G\,dm_\epsilon
 =\int_{Z\times\R}\left(\int_\R G(z,v)\varphi_\epsilon(v-w)\,dv\right)dm(z,w),
\]
and the commutator
\[
r_{\epsilon} :=  -\Div_{x,v } \big((\a f)\ast\varphi_{\epsilon}\big)+\Div_{x,v } \big(\a f_{\epsilon}\big)
\]
is a measure on \((0,T)\times \R^n\times \R\) such that
\begin{equation}\label{eq:zero}
\lim_{\epsilon\to 0} |r_\epsilon|\big((0,T)\times \R^n\times (c,d)\big)=0
\end{equation}
for every $c,d\in\R$ with $c<d$.
\end{proposition}

\begin{proof}
Convolving \eqref{f:kin} in the $v$ variable gives \eqref{feps}, hence we only have to verify the last part of the statement. To this end, we write \(r_\epsilon\) as
\[
\begin{split}
r_\eps&=\Div_x (\partial_v \B f_\epsilon)-\Div_x ((\partial_v \B f)_\epsilon)\\
&+\partial_v (a_{n+1} f_\epsilon)-\partial_v ((a_{n+1} f)_\epsilon):=r_{1,\epsilon}+r_{2,\epsilon}
\end{split}
\]
and we show that both \(r_{1,\epsilon}\) and \(r_{2,\epsilon}\)  are measures satisfying \eqref{eq:zero}.
Let us set $M:=\max\{|c|,|d|\}+1$, so that $v,v-\epsilon w\in[-M,M]$ for $v\in(c,d)$, $|w|\leq 1/2$
and $\epsilon\leq 1$.

\medskip
\noindent
\(\bullet\){\em Computation of \(r_{1,\epsilon}\):}\\
 If we test the distribution \(r_{1,\epsilon}\) with functions \(\phi(t,x,v)=\phi_1(t)\phi_2(x)\phi_3(v)\) and apply Fubini's theorem, we obtain
\begin{equation}\label{r1}
\begin{split}
\langle r_{1,\epsilon},\phi\rangle
 & =-\int_\R dv\int_0^T dt \, \phi_1(t) \phi_3(v)\int dw\, \varphi(w)
\\ & \qquad \times \int_{\R^n} dx\, D_{x} \phi_2(x) \cdot \big(\partial_v \B(x,v)-\partial_v \B(x,v-\epsilon w)\big) f(t,x,v-\epsilon w)\\
&=\int_\R dv\int_0^T dt \, \phi_1(t) \phi_3(v)\int dw\, \varphi(w)
\\ & \qquad \times \int_{\R^n}\phi_2(x)\,d\!\left(\Div_x\Big[(\bsmall_v-\bsmall_{v-\epsilon w}) f(t,\cdot,v-\epsilon w)\Big]\right)(x).
\end{split}
\end{equation}
For a.e.\ $t\in(0,T)$ we have $u(t,\cdot)\in BV(\R^n)$, $\uh(t,\cdot)=u(t,\cdot)$ $\Leb{n}$-a.e., and,
by the coarea formula, for a.e.\ $s\in\R$ the set
\(E_{t,s}:=\{x\in\R^n:\ u(t,x)>s\}\) has finite perimeter, with
\[
\int_\R P(E_{t,s},\R^n)\,ds=|Du(t,\cdot)|(\R^n).
\]
Moreover $f(t,\cdot,s)=\chi_{E_{t,s}}$ $\Leb{n}$-a.e., so that,
in the distributional divergence in \eqref{r1}, we can replace $f(t,\cdot,v-\epsilon w)$ by $\chi_{E_{t,v-\epsilon w}}$.
By Fubini's theorem, for a.e.\ $(v,w)\in(c,d)\times[-1/2,1/2]$, \eqref{f:dens} holds at both $v$ and $v-\epsilon w$.
For such a pair set
\[
\boldsymbol{\beta}:=\bsmall(\cdot,v)-\bsmall(\cdot,v-\epsilon w)\in\DM(\R^n),
\]
\[
\Div\boldsymbol\beta=\big(\f(\cdot,v)-\f(\cdot,v-\epsilon w)\big)\,\sigma,
\qquad
\|\boldsymbol\beta\|_\infty\leq\omega_M(\epsilon|w|),
\]
where the last estimate follows from (b8).
By the Leibniz rule (T2), for every set $E$ of finite perimeter we have
\(\Div(\boldsymbol\beta\chi_E)=\chi_E^*\,\Div\boldsymbol\beta+(\boldsymbol\beta,D\chi_E)\),
with \(|(\boldsymbol\beta,D\chi_E)|\leq\|\boldsymbol\beta\|_\infty|D\chi_E|\) and $0\leq\chi_E^*\leq 1$; hence
\[
|\Div(\boldsymbol\beta\chi_{E})|(\R^n)\leq
\int_{\R^n}\big|\f(x,v)-\f(x,v-\epsilon w)\big|\,d\sigma(x)
+\omega_M(\epsilon|w|)\,P(E,\R^n).
\]
The family of measures $\Div(\boldsymbol\beta\chi_{E_{t,v-\epsilon w}})$ is weak-$*$ measurable in $(t,v,w)$, as can be seen by testing with $\phi_2\in C^\infty_c(\R^n)$ in \eqref{r1} and using the density of $C^\infty_c(\R^n)$ in $C_c(\R^n)$ with respect to uniform convergence.
From \eqref{r1}, recalling that $\spt\varphi\subset[-1/2,1/2]$, we then obtain that \(r_{1,\epsilon}\) is a measure and that
\begin{equation}\label{i1}
\begin{split}
|r_{1,\epsilon}|((0,T)\times \R^n\times (c,d))
\le {} & T\int_{\R^n}d\sigma(x)\int\varphi(w)\,dw\int_c^d\big|\f(x,v)-\f(x,v-\epsilon w)\big|\,dv
\\ & +\omega_M(\epsilon/2)\int_0^T|Du(t,\cdot)|(\R^n)\,dt\,.
\end{split}
\end{equation}
Here we have used \eqref{f:dens} for a.e.\ $v$ and the joint measurability of $\f$ (see Section~\ref{s:ipo}).
The second term in \eqref{i1} goes to zero as $\epsilon\to 0$, since $u\in L^1((0,T);BV(\R^n))$.
As for the first term, for $\sigma$-a.e.\ $x$ the function $\f(x,\cdot)$ is bounded by $1$,
hence by the continuity of translations in $L^1(c-1,d+1)$ the inner integral tends to $0$
for every $|w|\leq 1/2$; since it is bounded by $2(d-c)$ and $\sigma(\R^n)<+\infty$ by (b7),
the first term in \eqref{i1} goes to zero by the dominated convergence theorem.

\medskip
\noindent
\(\bullet\){\em Computation of \(r_{2,\epsilon}\):}\\
Since $a_{n+1}(\cdot,v)=-\F(\cdot,v)\,\sigma$ and $\partial_v\F=\f$,
a direct computation (with the change of variables $s=v-\epsilon w$) shows that
\(r_{2,\epsilon}\) is given by the following measure:
\begin{equation}\label{r2}
\begin{split}
r_{2,\epsilon}=-\Big\{&\int \f(x,v)\, f(t,x,v-\epsilon w)\, \varphi(w)\,dw  \\
&+\int\frac{\F(x,v)-\F(x,v-\eps w)}{\epsilon}\, f(t,x,v-\epsilon w)\, \varphi'(w)\, dw \Big\}\,\Leb{1}_t\otimes\sigma\otimes\Leb{1}_v\,.
\end{split}
\end{equation}
By \eqref{f:estiv}, the term in braces is bounded by $\int(\varphi+|w\varphi'|)\,dw$, independently of $\epsilon$.
Since $(\Leb{1}_t\otimes\sigma\otimes\Leb{1}_v)\res(Z\times(c,d))$ is finite, dominated convergence
will give \eqref{eq:zero} for $r_{2,\epsilon}$ once we prove that this term tends to zero almost everywhere with respect to that measure.
To this end let us write
\begin{equation}\label{r22}
\begin{split}
&\int \f(x,v)\, f(t,x,v-\epsilon w)\, \varphi(w)\,dw
+\int\frac{\F(x,v)-\F(x,v-\eps w)}{\epsilon}\, f(t,x,v-\epsilon w)\, \varphi'(w)\, dw\\
&=\f(x,v)\int \big\{\varphi(w)+w\varphi'(w)\big\} f(t,x,v-\epsilon w)\,dw\\
&\quad+\int\Bigg\{\frac{\F(x,v)-\F(x,v-\eps w)}{\epsilon}- w\, \f(x,v) \Bigg\} f(t,x,v-\epsilon w)\, \varphi'(w)\, dw.
\end{split}
\end{equation}
For $\sigma$-a.e.\ $x$ and for every $v$ such that $\F(x,\cdot)$ is differentiable at $v$ with derivative $\f(x,v)$
(hence for a.e.\ $v$), the term in curly brackets in the second integral on the right-hand side of \eqref{r22}
tends to $0$ and is bounded by $2|w|$, so that the second integral goes to zero as \(\epsilon \to 0\).
For the first term, fix $(t,x)$ and take $v\neq\uh(t,x)$. Then
$f(t,x,v-\eps w)\to f(t,x,v)$ for every $w$, so the first term on the right-hand side of \eqref{r22} tends to
\[
 \f(x,v)\,f(t,x,v) \int [\varphi(w)+w\varphi'(w)]\, dw=0,
\]
since $\int w\varphi'(w)\,dw=-\int\varphi(w)\,dw$.
Finally, if $E\subset Z$ is $\H^n$-negligible, then $|r_{2,\epsilon}|(E\times\R)=0$ by \eqref{r2}.
For a.e.\ $v$, the slice of $r_{1,\epsilon}$ is a Radon measure by the estimate leading to \eqref{i1}
and is the space-time divergence of the bounded field
$\alphab(\cdot,v)f_\epsilon-((\alphab f)*\varphi_\epsilon)(\cdot,v)$.
Its first component is zero. Proposition~\ref{p:basicVF}(i) and integration in $v$ on bounded intervals
therefore give $|r_{1,\epsilon}|(E\times\R)=0$ as well.
\end{proof}

By the definition of $m_\epsilon$ in Proposition~\ref{fepsilon}, $\partial_v m_\epsilon$ is a finite signed measure, given by the same formula
with $\varphi_\epsilon'$ in place of $\varphi_\epsilon$.
By Lemma~\ref{l:mv}, for every Borel set $E\subset Z$ we have
\[
 |\partial_v m_\epsilon|(E\times\R)
 \leq\|\varphi_\epsilon'\|_1\,m(E\times\R)
 \leq 2\|u\|_\infty\|\varphi_\epsilon'\|_1\,\Lambda(E).
\]
Thus $m_\epsilon$ and $|\partial_v m_\epsilon|$ vanish on cylinders over $\H^n$-null sets.
For bounded Borel $G$ which is $C^1$ in $v$ with bounded derivative and compact velocity support, Fubini gives
\begin{equation*}
 \int G\,d(\partial_v m_\epsilon)
 =\int\!\left[\int G(z,v)\varphi_\epsilon'(v-w)\,dv\right]dm(z,w)
 =-\int\partial_vG\,dm_\epsilon .
\end{equation*}

\subsection{The equation for the square}
To derive the evolution equation for $\fe^2$, we introduce the differential operator
\[
Lg(t,x,v):=\partial_t g(t,x,v)+
\Div_{x,v}[\a(x,v)g(t,x,v)].
\]
For $z\in Z$ let $u^\pm(z)$ denote the space-time traces on $J_u$ and set $u^\pm(z)=\widetilde u(z)$
at points of approximate continuity. Choose bounded Borel versions, assigning zero on the remaining
$\H^n$-null set. On $(0,T)\times\mathcal N$ we use the orientation of Section~\ref{s:RH}.
Elsewhere only symmetric expressions in these traces occur.
With $\Phi(r)=\int_{-\infty}^r\varphi(s)\,ds$ set
\[
 \begin{split}
 f^*(z,v)&=\tfrac12\big[\chi(v,u^+(z))+\chi(v,u^-(z))\big],\\
 f_\epsilon^*(z,v)&=(f^*\ast_v\varphi_\epsilon)(z,v)
 =\tfrac12\left[\Phi\left(\frac{u^+(z)-v}{\epsilon}\right)
              +\Phi\left(\frac{u^-(z)-v}{\epsilon}\right)\right].
 \end{split}
\]
Here $f^*(z,\cdot)$ is understood as a class modulo $dv$-null sets.
Since $\fe(z,v)=\Phi((\uh(z)-v)/\epsilon)$, the trace property of $u$ shows that
$f_\epsilon^*$ is the precise representative in $z$ simultaneously for every $v$
outside a common $\H^n$-null set. In particular it is smooth in $v$ there.
The velocity flux uses $\fe$ evaluated at $\uh$, whereas the space-time pairing uses $f_\epsilon^*$.
These values can differ on the interface.

\begin{lemma} \label{fepsilonquadro}
The function $f_\epsilon^2$ satisfies the following equation
\[
\begin{split}
Lf^2_\epsilon
& = 2f_\epsilon^*Lf_\epsilon
+\Resto[\fe]
\end{split}
\]
that is
\begin{multline}\label{fepsquadro1}
\partial_t f^2_\epsilon(t,x,v)+
\Div_{x,v}[\a(x,v)f^2_\epsilon(t,x,v)]
\\ = 2(f_\epsilon(t,x,v))^*[\partial_{v}(m_\epsilon(t,x,v))+r_\epsilon]
+\Resto[\fe]
\end{multline}
where $f_\epsilon^*$ is the precise representative in $z$ defined above and
\begin{equation}\label{resto0}
\begin{split}
\Resto[\fe] := \Big\{&
[\partial_v B^{+}-\partial_v B^{-}]
\big(\fe^+ - \fe\big)
\big(\fe - \fe^-\big)\\
&+\big(\fe^+ - \fe+\fe^- - \fe\big) [B^{+} - B^{-}] \partial_v\fe\,\Big\} \L^1_t\otimes (\H^{n-1}\res \mathcal N)\otimes \L^1_v\,.
\end{split}
\end{equation}
Here we use \eqref{shortahand1}. The functions $\fe^\pm$ are the traces on $(0,T)\times\mathcal N\times\R$,
whereas $\fe$ is evaluated at $\uh$. By Lemma~\ref{l:traces}, $\partial_v B^\pm(x,v)=\gamma^\pm(x,v)$.
For two solutions the identity $Lg^2=2g^*Lg+\Resto[g]$ also holds for
$g=f_{1\epsilon}-f_{2\epsilon}$, with $g^*=f_{1\epsilon}^*-f_{2\epsilon}^*$ and
$g^\pm=f_{1\epsilon}^\pm-f_{2\epsilon}^\pm$ in \eqref{resto0}.
\end{lemma}

\begin{proof}
Let $g=\fe$. Recall that $g(t,x,v)=\Phi((\uh(t,x)-v)/\epsilon)$ with $\Phi$ smooth and nondecreasing.
Hence, for every $v$, $g(\cdot,\cdot,v)\in BV_{\rm loc}((0,T)\times\R^n)\cap L^\infty$, its traces on $(0,T)\times\mathcal N$ are
$g^\pm=\Phi((u^\pm-v)/\epsilon)$, and $g^*=(g^++g^-)/2$ $\H^n$-a.e.\ on $(0,T)\times\mathcal N$;
moreover, $g^*=g$ $\Leb{n+1}$-a.e.\ in $(0,T)\times\R^n$, since $\uh=u$ $\Leb{n+1}$-a.e.

Fix $v$ such that \eqref{f:dens} holds (hence for a.e.\ $v$), and consider the space-time field
$\boldsymbol\alpha_v:=\alphab(\cdot,v)=(1,\bsmall(\cdot,v))\in\DM((0,T)\times\R^n)$ of Section~\ref{s:formulation},
with $\Div_{t,x}\boldsymbol\alpha_v=\f(\cdot,v)\,\Leb{1}_t\otimes\sigma$.
By (T2) and the signed product rule (T3), \cite[(38)]{CD3}, applied in $(0,T)\times\R^n$,
\[
\begin{split}
\partial_tg+\Div_x(\bsmall_v\,g) & =\Div_{t,x}(g\,\boldsymbol\alpha_v)=g^*\,\Div_{t,x}\boldsymbol\alpha_v+(\boldsymbol\alpha_v,D_{t,x}g),
\\
\partial_t(g^2)+\Div_x(\bsmall_v\,g^2) & =(g^2)^*\,\Div_{t,x}\boldsymbol\alpha_v+2g^*(\boldsymbol\alpha_v,D_{t,x}g),
\end{split}
\]
so that
\begin{equation}\label{f:L1}
\partial_t(g^2)+\Div_x(\bsmall_v\,g^2)-2g^*\big[\partial_tg+\Div_x(\bsmall_v\,g)\big]
=\big[(g^2)^*-2(g^*)^2\big]\,\f(\cdot,v)\,\Leb{1}_t\otimes\sigma .
\end{equation}
On the other hand, since $a_{n+1}(\cdot,v)=-\F(\cdot,v)\,\sigma$ and $\partial_v\F=\f$, we have
\begin{equation}\label{f:L2}
\partial_v(a_{n+1}g^2)-2g^*\partial_v(a_{n+1}g)
=-\Big[\f\,\big(g^2-2g^*g\big)+2\F\,(g-g^*)\,\partial_vg\Big]\,\Leb{1}_t\otimes\sigma\otimes\Leb{1}_v ,
\end{equation}
where $g$ is evaluated at $\uh$.
Summing \eqref{f:L1} (integrated with respect to $v$) and \eqref{f:L2}, we obtain
\[
Lg^2-2g^*Lg=\Big\{\f\,\big[(g^2)^*-2(g^*)^2-g^2+2g^*g\big]-2\F\,(g-g^*)\,\partial_vg\Big\}\,\Leb{1}_t\otimes\sigma\otimes\Leb{1}_v .
\]
Since $\sigma\res(\R^n\setminus\mathcal N)\ll\Leb{n}$ and $g^*=g$ $\Leb{n+1}$-a.e., the right-hand side vanishes outside $(0,T)\times\mathcal N\times\R$.
On $(0,T)\times\mathcal N$ we have $g^*=(g^++g^-)/2$ and $(g^2)^*=((g^+)^2+(g^-)^2)/2$, so that
\[
(g^2)^*-2(g^*)^2-g^2+2g^*g=(g^+-g)(g-g^-),
\qquad
-2(g-g^*)=g^++g^--2g .
\]
Finally, by \eqref{f:dens}, \eqref{mmm} and Lemma~\ref{l:traces},
\[
\begin{aligned}
 \f(\cdot,v)\,(\sigma\res\mathcal N)&=(\partial_vB^+-\partial_vB^-)(\cdot,v)\,(\H^{n-1}\res\mathcal N)
 &&\text{for a.e.\ }v,\\
 \F(\cdot,v)\,(\sigma\res\mathcal N)&=(B^+-B^-)(\cdot,v)\,(\H^{n-1}\res\mathcal N)
 &&\text{for every }v .
\end{aligned}
\]
This proves that $Lg^2=2g^*Lg+\Resto[g]$, and \eqref{fepsquadro1} follows from Proposition~\ref{fepsilon}.
The same argument applies to $g=f_{1\epsilon}-f_{2\epsilon}$, where $f_{j\epsilon}$ are associated with two entropy solutions $u_1$, $u_2$:
in this case $g^\pm=\Phi((u_1^\pm-v)/\epsilon)-\Phi((u_2^\pm-v)/\epsilon)$, and the identity $g^*=(g^++g^-)/2$ on $(0,T)\times\mathcal N$
still holds, since it holds for $f_{1\epsilon}$ and $f_{2\epsilon}$.
\end{proof}

\subsection{The interface limit}
The following lemma, proved in \cite[Lemma~4.4]{CDD},
will be used in the proof of Lemma~\ref{prop.19} and in Appendix~\ref{app:W}.
\begin{lemma}\label{tecnico}
Let \(\varphi_\epsilon\) be the mollifiers introduced in Section~\ref{ss:comm} and let \(h_1, h_2\colon\R \to \R\) be two bounded and uniformly continuous functions. Then, for every \(u\,,\hat u\in \R\),
\begin{equation}\label{ladri0}
\lim_{\epsilon\to 0}\int
h_1(v)\, (\delta_u\ast\varphi_\epsilon)(v)\,
\big([h_2(\cdot)\chi(\cdot,\uh)]\ast\varphi_\epsilon\big)(v)\,dv
= h_1(u) \, h_2(u)\, \chi(u, \uh)\,.
\end{equation}
Here \(\chi(u,\uh)\) is defined according to \eqref{defchi}.
\end{lemma}

\begin{proof}
For completeness, we give a short proof.
Denote by $I_\epsilon$ the integral on the left-hand side of \eqref{ladri0}.
Expanding the convolutions and setting $v=u+\epsilon s$ and $w=u+\epsilon(s-r)$,
where $w$ is the integration variable in the second convolution, we obtain
\[
\begin{aligned}
I_\epsilon=\iint_{\R^2} & h_1(u+\epsilon s)\,h_2(u+\epsilon(s-r))\\
&\times\chi(u+\epsilon(s-r),\uh)\,\varphi(s)\varphi(r)\,ds\,dr.
\end{aligned}
\]
The absolute value of the integrand is bounded by
$\|h_1\|_\infty\|h_2\|_\infty\varphi(s)\varphi(r)$.
If $u\neq\uh$, the conclusion follows from the continuity of $h_1$, $h_2$
and $\chi(\cdot,\uh)$ at $u$ and the dominated convergence theorem.
If $u=\uh$, then for every $\epsilon>0$ we have
\[
\chi(u+\epsilon(s-r),u)=\one_{\{s<r\}}
\qquad\text{for a.e.\ }(s,r)\in\R^2.
\]
Exchanging $s$ and $r$ and using $\int_\R\varphi=1$, we obtain
\[
\iint_{\{s<r\}}\varphi(s)\varphi(r)\,ds\,dr
=\iint_{\{s>r\}}\varphi(s)\varphi(r)\,ds\,dr
=\frac12=\chi(u,u).
\]
The conclusion again follows by dominated convergence.
\end{proof}

For $R>0$, we use the nonnegative test function $\psi_R\in C^\infty_c(\R^{n+1})$ defined as in \cite[(59)]{CDD} by
\begin{equation}\label{f:testf}
\psi_R(x,v)=\kappa\left(\frac{x}{R}\right)\phi_R(v),
\end{equation}
with $\kappa\in C^\infty_c(\R^n)$\,, $\phi_R\in C^\infty(\R)$\,, $0\leq\kappa,\phi_R\leq1$, $\phi_R(v)=1$ if $|v|\leq R$\,,
$\phi_R(v)=0$ if $|v|\geq R+1$\,, $\kappa(x)=1$ if $|x|\leq 1$ and $|\phi'_R|\leq 2$\,.
\bigskip

\begin{lemma}\label{prop.19}
Let $u$ be a kinetic solution of \eqref{f:scalar}. For $z=(t,x)\in Z$ define the measure in $v$
\[
 \nu_z:=\delta_{u^+(z)}+\delta_{u^-(z)}=-2\partial_vf^*(z,\cdot).
\]
Writing $(\nu*_v\varphi_\epsilon)(z,v):=(\nu_z*\varphi_\epsilon)(v)$, we have
\begin{equation}\label{f:prop19}
\begin{split}
\lim_{R\to+\infty}\lim_{\epsilon\to0} & \int_{Z\times\R}(\nu*_v\varphi_\epsilon)\,\psi_R\,dm_\epsilon
\\ = {} &
- \lim_{R\to+\infty}\lim_{\epsilon\to0}
\int_{Z\times\R}\psi_R(x,v)\,d\Resto[\fe]
\\
= {} &
\int_0^T \int_{\mathcal {N}} Q(u)\,d\H^{n-1}\,dt\,,
\end{split}
\end{equation}
where (recall \eqref{shortahand1})
\begin{equation}\label{defQ}
\begin{split}
Q(u)={}&
\big[\chi(u^-,u^+)-\chi(u^-,\uh)\big]
\big[B^+(u^-)-B^-(u^-)\big]\\
&+\big[\chi(u^+,u^-)-\chi(u^+,\uh)\big]
\big[B^+(u^+)-B^-(u^+)\big]\,.
\end{split}
\end{equation}
\end{lemma}

\begin{proof}
We first let $\epsilon\downarrow0$ with $R>\|u\|_\infty+1$ fixed and then let $R\to\infty$.
By \eqref{fepsquadro1} and \eqref{feps}, and since $-2\partial_vf_\epsilon^*=\nu*_v\varphi_\epsilon$, we have
\[
L(f_\epsilon^2-f_\epsilon)=(2f_\epsilon^*-1)\,\partial_vm_\epsilon+(2f_\epsilon^*-1)\,r_\epsilon+\Resto[\fe].
\]
Test this identity with $\tau_\delta(t)\psi_R(x,v)$, where $0\leq\tau_\delta\leq1$ is smooth,
compactly supported in $(0,T)$, equal to one on $[\delta,T-\delta]$, and monotone on each end interval.
Its total variation is two. As $\delta\downarrow0$, continuity in $L^1_{\rm loc}$ of $f_\epsilon$
and $f_\epsilon^2$ gives the endpoint terms, and dominated convergence applies to the measure terms.
Integrating by parts in $v$ as justified after the proof of Proposition~\ref{fepsilon}, we obtain
\[
\begin{split}
\int_{Z\times\R}(\nu*_v\varphi_\epsilon)\,\psi_R\,dm_\epsilon
= {} & \int(f_\epsilon^2-f_\epsilon)(T)\,\psi_R-\int(f_\epsilon^2-f_\epsilon)(0)\,\psi_R
\\ & -\int_0^T\!\!\int(f_\epsilon^2-f_\epsilon)\,\nabla_x\psi_R\cdot\bsmall\,dx\,dv\,dt
\\ & -\int_0^T\!\!\int(f_\epsilon^2-f_\epsilon)\,\partial_v\psi_R\,da_{n+1}\,dt
-\int_{Z\times\R}(1-2f_\epsilon^*)\,\partial_v\psi_R\,dm_\epsilon
\\ & -\int_{Z\times\R}(2f_\epsilon^*-1)\,\psi_R\,dr_\epsilon
-\int_{Z\times\R}\psi_R\,d\Resto[\fe].
\end{split}
\]
At each endpoint $s\in\{0,T\}$, $f_\epsilon(s,x,v)\to f(s,x,v)\in\{0,1\}$ off the graph
$v=u(s,x)$, which has zero Lebesgue measure. Since $0\leq f_\epsilon\leq1$ and $\psi_R$ has compact support,
both endpoint terms tend to zero by dominated convergence.
The term containing $\nabla_x\psi_R$ tends to zero by the same argument in $(t,x,v)$.
The term containing $a_{n+1}$ also tends to zero by dominated convergence:
$|a_{n+1}(\cdot,v)|\leq |v|\sigma$, since $|\F(x,v)|\leq|v|$, and
$f_\epsilon^2\to f^2=f$ for
$\Leb{1}_t\otimes(\Leb{n}+\sigma)_x\otimes\Leb{1}_v$-a.e.\ point.
The term containing $\partial_v\psi_R$ and $m_\epsilon$ vanishes for $\epsilon<1$, since
$\spt m_\epsilon\subseteq[0,T]\times\R^n\times[-\|u\|_\infty-\epsilon,\|u\|_\infty+\epsilon]$ and $\partial_v\psi_R=0$ for $|v|\leq R$; this is the point where the support property of $m$ (Theorem~\ref{equivalence}, Step~1),
i.e.\ the normalization \eqref{eq:822222}, is used
(with the normalization of \cite[(48)]{CDD}, $m$ does not have finite mass in general, see Remark~\ref{r:normalization}).
The commutator term tends to zero by Proposition~\ref{fepsilon}, since $|2f_\epsilon^*-1|\leq1$.

It remains to compute $-\int_{Z\times\R}\psi_R\,d\Resto[f_\epsilon]$.
We first integrate in $v$ at a point $(t,x)$ of the cylinder where the traces are defined, suppressing the measure
$dt\,d\H^{n-1}(x)$ in the following formulas. Write $h(v):=B^+(x,v)-B^-(x,v)$,
$A_\epsilon^\pm(v):=f_\epsilon^\pm(v)-f_\epsilon(v)$.
By \eqref{resto0},
\[
\begin{split}
-\int\psi_R\,d\Resto[f_\epsilon]
={}&\int \psi_R\,\partial_v h\,A_\epsilon^+A_\epsilon^-\,dv
-\int\psi_R\,h(A_\epsilon^++A_\epsilon^-)\partial_v f_\epsilon\,dv .
\end{split}
\]
For $R>\|u\|_\infty+1$ and sufficiently small $\epsilon$, $\partial_v\psi_R=0$ on the supports
of $A_\epsilon^\pm$. Integration by parts in $v$ in the first term therefore yields
\[
-\int\psi_R\,d\Resto[f_\epsilon]
=-\int h\psi_R\left[
(\partial_vA_\epsilon^+)A_\epsilon^-
+A_\epsilon^+(\partial_vA_\epsilon^-)
+(A_\epsilon^++A_\epsilon^-)\partial_v f_\epsilon\right]\,dv.
\]
Here
\[
\partial_vA_\epsilon^\pm=(\delta_{\uh}-\delta_{u^\pm})*\varphi_\epsilon,
\qquad
\partial_v f_\epsilon=-\delta_{\uh}*\varphi_\epsilon.
\]
The terms containing $\delta_{\uh}*\varphi_\epsilon$ cancel identically.
On the remaining supports $\psi_R(x,v)=\kappa(x/R)$.
Applying \eqref{ladri0} in Lemma~\ref{tecnico} with the factor $h\psi_R$ gives the limit
\[
 \kappa(x/R)\left\{h(u^-)\big[\chi(u^-,u^+)-\chi(u^-,\uh)\big]
 +h(u^+)\big[\chi(u^+,u^-)-\chi(u^+,\uh)\big]\right\}
 =\kappa(x/R)Q(u).
\]
Each mollified atom has mass one, $|A_\epsilon^\pm|\leq1$ and
$|h(v)|\leq2(\|u\|_\infty+1)\|\bsmall\|_\infty$ on these supports for $\epsilon<1$.
Since $T\H^{n-1}(\mathcal N)<\infty$, dominated convergence first as $\epsilon\downarrow0$
and then as $R\to\infty$ proves \eqref{f:prop19}. Formula \eqref{defQ} agrees with \cite[(61)]{CDD}.
\end{proof}

\section{Uniqueness}
\label{s:uniqueness}
We prove Theorem~\ref{thm:uniquenessentropic} by first establishing contraction for the kinetic functions.
Let $u_1,u_2$ be entropy solutions of \eqref{f:scalar} with good representatives $\uh_1,\uh_2$.
For $j=1,2$, let $f_j(t,x,v)=\chi(v,\uh_j(t,x))$ and let $m_j$ be the associated kinetic measure.
At $t=0,T$ we use the $L^1_{\rm loc}$ extensions of $f_j$ defined in Section~\ref{s:kinetic}.
We write $f_{j\epsilon}=f_j*_v\varphi_\epsilon$, $m_{j\epsilon}=m_j*_v\varphi_\epsilon$ and
denote by $r_\epsilon^{(j)}$ the commutator in Proposition~\ref{fepsilon} for $u_j$.

\begin{theorem}\label{uniqueness}
Let $u_1$ and $u_2$ be entropy solutions of \eqref{f:scalar}. Then their kinetic functions satisfy the contraction estimate
\[
\int_{\R^{n+1}}\
|f_1-f_2|(T,x,v)
\ dx\,dv
\leq \int_{\R^{n+1}}\
|f_1-f_2|(0,x,v)
\ dx\,dv \,.
\]
\end{theorem}

\begin{proof}[Proof of Theorem~\ref{thm:uniquenessentropic} assuming Theorem~\ref{uniqueness}]
Fix $t\in(0,T]$. To apply Theorem~\ref{uniqueness} on $(0,t)$, set
$M_j(t)=\|u_j\|_{L^\infty((0,t)\times\R^n)}$ and project $\uh_j$ onto $[-M_j(t),M_j(t)]$.
Continuity in $L^1$ preserves this bound a.e.\ in space on every time slice, and
Definition~\ref{d:good} gives the bound $\H^{n-1}$-a.e.\ in space for a.e.\ time.
Since $\sigma$ vanishes on $\H^{n-1}$-null sets, the projection changes neither the slice classes nor the entropy measures.
Applying Theorem~\ref{uniqueness} on the shorter interval gives \eqref{eq:contrattivo} by Fubini's theorem and
$\int_\R|\chi(v,a)-\chi(v,b)|\,dv=|a-b|$. At $t=0$ equality holds.
\end{proof}

\begin{proposition}
For every $\psi\in C^\infty_c(\R^{n+1})$ we have
\begin{equation}\label{f:contr1}
\begin{split}
\int_{\R^{n+1}}\
|f_1-f_2|(T,x,v)&
\, \psi(x,v)\ dx\,dv
\leq \int_{\R^{n+1}}\
|f_1-f_2|(0,x,v)
\, \psi(x,v)\ dx\,dv
\\ &
+\limsup_{\epsilon\to0}\Big[-\int_{Z\times\R}
2\partial_v[(f_{1\epsilon}-f_{2\epsilon})^*\psi]
\,d(m_{1\epsilon}-m_{2\epsilon})
\\&\qquad\qquad
+\int_{Z\times\R}\psi\, d\Resto[f_{1\epsilon}-f_{2\epsilon}]\Big]
\\ & +
\int_0^T \int_{\R^{n+1}} |f_1-f_2|\,
\nabla_{x}\psi\cdot \bsmall(x,v)\, dx\, dv\, dt
\\ &+
 \int_0^T \int_{\R^{n+1}} |f_1-f_2|\,
\partial_{v}\psi\, da_{n+1}(x,v)\, dt
\,,
\end{split}
\end{equation}
where \(\Resto[f_{1\epsilon}-f_{2\epsilon}]\) is defined according to \eqref{resto0}.
\end{proposition}

\begin{proof}
Let $g=f_{1\epsilon}-f_{2\epsilon}$. Proposition~\ref{fepsilon} gives
$Lg=\partial_v(m_{1\epsilon}-m_{2\epsilon})+r_\epsilon^{(1)}-r_\epsilon^{(2)}$,
and Lemma~\ref{fepsilonquadro} gives
$Lg^2=2g^*Lg+\Resto[g]$.
Testing this identity with $\tau_\delta(t)\psi(x,v)$, letting $\delta\to0$ as in the proof of Lemma~\ref{prop.19},
and integrating by parts in $v$ the term containing $\partial_v(m_{1\epsilon}-m_{2\epsilon})$, we get
\[
\begin{split}
\int g^2(T)\,\psi-\int g^2(0)\,\psi
= {} & \int_0^T\!\!\int g^2\,\nabla_{x,v}\psi\cdot d\a\,dt
-\int_{Z\times\R} 2\partial_v(g^*\psi)\,d(m_{1\epsilon}-m_{2\epsilon})
\\ & +\int_{Z\times\R} 2g^*\psi\,d(r_\epsilon^{(1)}-r_\epsilon^{(2)})
+\int_{Z\times\R}\psi\,d\Resto[g].
\end{split}
\]
As $\epsilon\to0$, the third term on the right-hand side tends to zero by \eqref{eq:zero},
since $|g^*|\leq1$ and $\psi$ has compact support.
The first term converges by dominated convergence, since $|g|\leq1$,
$g^2\to(f_1-f_2)^2=|f_1-f_2|$ for $\Leb{1}_t\otimes(\Leb{n}+\sigma)_x\otimes\Leb{1}_v$-a.e.\ point
and $|\a|\aac(\Leb{n}+\sigma)\otimes\Leb{1}_v$.
At each endpoint $s\in\{0,T\}$ the same convergence holds off the two graphs $v=u_j(s,x)$,
which are Lebesgue null. Dominated convergence therefore applies to the left-hand side as well.
Taking the $\limsup$ of the remaining terms we obtain \eqref{f:contr1}.
\end{proof}

\begin{proposition}\label{uniqueness1}
With the notation above,
\begin{equation}\label{f:contr}
\begin{split}
\int_{\R^{n+1}}\
|f_1-f_2|(T,x,v)
\ dx\,dv
&\leq \int_{\R^{n+1}}\
|f_1-f_2|(0,x,v)
\ dx\,dv \\
&+\int_0^T \int_{\mathcal N} \W(u_1,u_2)d\H^{n-1}dt
\,,
\end{split}
\end{equation}
where
\begin{equation}\label{57bis}
\begin{split}
 \W(u_1,u_2)
  := {}
& B^+(u_1^+)\big[-2\chi(u_1^+,u_2^+)+2\chi(u_1^-,u_2^-)\big]\\
+ &
B^+(u_2^+)\big[-2\chi(u_2^+,u_1^+)+2\chi(u_2^-,u_1^-)\big]\,.
\end{split}
\end{equation}
\end{proposition}

\begin{proof}
We follow the strategy of \cite[Proposition~5.3]{CDD}. In Appendix~\ref{app:W} we compute
the restriction of each kinetic measure to $(0,T)\times\mathcal N\times\R$
using the normalization \eqref{eq:822222} and derive \eqref{f:contr}.
\end{proof}

\begin{proof}[Proof of Theorem~\ref{uniqueness}]
By Proposition \ref{uniqueness1}, it remains to prove that $\W(u_1,u_2)\leq 0$ at $\H^n$-a.e.\ point of $(0,T)\times\mathcal N$.
Since $\chi(a,b) + \chi(b,a) = 1$ for every $a,b\in\R$, we have
\begin{equation}\label{f:restopos}
\frac12\,\W(u_1,u_2) = (\chi^+ - \chi^-) \left[
B^+(u_2^+) - B^+(u_1^+)\right],
\qquad \chi^{\pm} := \chi(u_1^{\pm}, u_2^{\pm}).
\end{equation}
If $\sign(u_2^+-u_1^+) = \sign(u_2^--u_1^-)$, then
$\chi^+ = \chi^-$ and there is nothing to prove.
If $u_1^+=u_2^+$, the bracket in \eqref{f:restopos} vanishes; if $u_1^-=u_2^-$, then
$B^+(u_1^+)=B^-(u_1^-)=B^-(u_2^-)=B^+(u_2^+)$ by \eqref{eq:RH21111111}, and again $\W(u_1,u_2)=0$.
Exchanging the roles of $u_1$ and $u_2$ if necessary, we can thus assume that
$u_1^+ < u_2^+$ and $u_2^- < u_1^-$, so that $\chi^+-\chi^-=1$, and we have to show that
\begin{equation}\label{f:restopos2}
B^+(u_2^+) \leq B^+(u_1^+)
\quad\text{or, equivalently by \eqref{eq:RH21111111},}\quad
B^-(u_2^-) \leq B^-(u_1^-).
\end{equation}
Recall that $\uh_j$ lies in the closed interval with endpoints $u_j^-$ and $u_j^+$, $j=1,2$.

Assume first $u_1^-<u_1^+$. Then $u_2^-<u_1^-<u_1^+<u_2^+$ and $\uh_2\in[u_2^-,u_2^+]$.
If $\uh_2\geq u_1^-$, then \eqref{Subcase2b(iv)} applied to $u_2$ with $c=u_1^-$ gives $B^-(u_2^-)\leq B^-(u_1^-)$;
if $\uh_2< u_1^-$, then \eqref{Subcase2b(iii)} applied to $u_2$ with $c=u_1^+$ gives $B^+(u_2^+)\leq B^+(u_1^+)$.

Assume now $u_1^+\leq u_1^-$, so that $\uh_1\in[u_1^+,u_1^-]$.
If $u_2^+\leq\uh_1$, then \eqref{Subcase1b(iv)} applied to $u_1$ with $c=u_2^+$ gives $B^+(u_2^+)\leq B^+(u_1^+)$.
If $u_2^-\geq\uh_1$, then \eqref{Subcase1b(iii)} applied to $u_1$ with $c=u_2^-$ gives $B^-(u_2^-)\leq B^-(u_1^-)$.
Otherwise $u_2^-<\uh_1<u_2^+$, so that $\uh_2\in[u_2^-,u_2^+]$ and $\uh_1\in I(u_2^-,u_2^+)$.
If $\uh_2\geq\uh_1$, then \eqref{Subcase2b(iv)} applied to $u_2$ and \eqref{Subcase1b(iii)} applied to $u_1$, both with $c=\uh_1$, give
$B^-(u_2^-)\leq B^-(\uh_1)\leq B^-(u_1^-)$;
if $\uh_2\leq\uh_1$, then \eqref{Subcase2b(iii)} applied to $u_2$ and \eqref{Subcase1b(iv)} applied to $u_1$, both with $c=\uh_1$, give
$B^+(u_2^+)\leq B^+(\uh_1)\leq B^+(u_1^+)$.

In all cases \eqref{f:restopos2} holds, and the proof is complete.
\end{proof}

\appendix
\section{Proof of Proposition~\ref{uniqueness1}}\label{app:W}

Set $M=\max_j\|u_j\|_\infty$, fix $R>M+1$ and take $0<\epsilon<1$.
We apply \eqref{f:contr1} with $\psi=\psi_R$ as in \eqref{f:testf}, letting $\epsilon\downarrow0$ before sending $R$ to infinity.
The last two integrals in \eqref{f:contr1} tend to $0$: indeed, for $R>\max_j\|u_j\|_\infty+1$ we have $\partial_v\psi_R=0$ where $f_1\neq f_2$,
while $|\nabla_x\psi_R|\leq C/R$ and $\int_\R|f_1-f_2|\,dv=|u_1-u_2|\in L^1((0,T)\times\R^n)$.

Let $\nu_j:=\delta_{u_j^+}+\delta_{u_j^-}=-2\partial_vf_j^*$, $j=1,2$. Since $\spt m_j\subseteq[0,T]\times\R^n\times[-\|u_j\|_\infty,\|u_j\|_\infty]$,
we have $\partial_v\psi_R=0$ on the supports of $m_{j\epsilon}$ and hence
\[
-\int_{Z\times\R} 2\partial_v[(f_{1\epsilon}-f_{2\epsilon})^*\psi_R]\,d(m_{1\epsilon}-m_{2\epsilon})
=I_1+I_2+I_3+I_4,
\]
where
\[
I_1:=\int_{Z\times\R}(\nu_1*\varphi_\epsilon)\psi_R\,dm_{1\epsilon},\quad
I_2:=\int_{Z\times\R}(\nu_2*\varphi_\epsilon)\psi_R\,dm_{2\epsilon},
\]
\[
I_3:=-\int_{Z\times\R}(\nu_2*\varphi_\epsilon)\psi_R\,dm_{1\epsilon},\quad
I_4:=-\int_{Z\times\R}(\nu_1*\varphi_\epsilon)\psi_R\,dm_{2\epsilon}.
\]

\smallskip
\noindent\textit{The terms $I_1$, $I_2$.}
By the fixed-$R$ calculation in Lemma~\ref{prop.19},
\[
 \lim_{\epsilon\downarrow0}(I_1+I_2)
 =\int_0^T\!\int_{\mathcal N}\kappa(x/R)\,[Q(u_1)+Q(u_2)]\,d\H^{n-1}\,dt .
\]

\smallskip
\noindent
\textit{The terms $I_3$, $I_4$.}
Since $m_1\geq0$ and $(\nu_2*\varphi_\epsilon)\psi_R\geq0$, we have $I_3\leq-\int_{Z\times\R}(\nu_2*\varphi_\epsilon)\psi_R\,dm^s_{1\epsilon}$,
where $m_j^s:=m_j\res((0,T)\times\mathcal N\times\R)$ and $m^s_{j\epsilon}=m_j^s*_v\varphi_\epsilon$.
Here the superscript $s$ denotes only the restriction to this cylinder, which commutes with convolution in $v$.
For every $v\in\R$ and for a.e.\ $z=(t,x)\in(0,T)\times\R^n$ we have
\[
\int_v^{+\infty}\alphab(z,w)\,\chi(w,u_j(z))\,dw=\Bh(z,\max\{u_j(z),v\})-\Bh(z,v).
\]
The function $\max\{u_j,v\}$ belongs to $BV_{\rm loc}((0,T)\times\R^n)\cap L^\infty((0,T)\times\R^n)$,
and its traces on $(0,T)\times\mathcal N$ are $\max\{u_j^\pm,v\}$.
Hence, by (T1) and \cite[(28)--(30)]{CD4}, applied in $(0,T)\times\R^n$ to the field $\alphab$, and by Proposition~\ref{tracceF},
the normal traces on $(0,T)\times\mathcal N$ of the field above are
\[
B^\pm(x,\max\{u_j^\pm,v\})-B^\pm(x,v)=\big(B^\pm(x,u_j^\pm)-B^\pm(x,v)\big)\,\chi(v,u_j^\pm).
\]
By Lemma~\ref{l:mv} and \eqref{f:trA},
\[
 dm_j^s=D_j(v)\,dt\,d(\H^{n-1}\res\mathcal N)(x)\,dv ,
\]
where the dependence on $(t,x)$ is suppressed and
\[
\begin{split}
D_j(v) = {} &
\big(B^+(v)-B^+(u_j^+)\big)\chi(v,u_j^+)
-\big(B^-(v)-B^-(u_j^-)\big)\chi(v,u_j^-)
\\ &
\quad -\big(B^+(v)-B^-(v)\big)\chi(v,\uh_j).
\end{split}
\]
Use this version of $D_j$ at every evaluation point, with the half-value convention \eqref{defchi}.
For $|v|\leq M+1$, one has $|B^\pm(v)|\leq C_M:=(M+1)\|\bsmall\|_\infty$ and $|D_j(v)|\leq6C_M$.
Thus the velocity integral in the interface bound for $I_3$ is bounded in absolute value by $12C_M$,
since the two mollified atoms each have mass one. By Lemma~\ref{tecnico}, applied term by term
with the flux factors extended from $[-M-1,M+1]$ to bounded Lipschitz functions,
and dominated convergence on the cylinder,
\[
\limsup_{\epsilon\to0}I_3\leq-\int_0^T\!\!\int_{\mathcal N}\big[D_1(u_2^+)+D_1(u_2^-)\big]\,\kappa(x/R)\,d\H^{n-1}\,dt,
\]
and similarly for $I_4$, with the roles of $u_1$ and $u_2$ exchanged.

\smallskip
\noindent
\textit{The remainder.}
Let $g:=f_{1\epsilon}-f_{2\epsilon}$ and $h:=B^+-B^-$.
Arguing as in the proof of Lemma~\ref{prop.19}, by \eqref{resto0} and Lemma~\ref{tecnico}, using
$\partial_v(g^\pm-g)=(\delta_{\uh_1}-\delta_{u_1^\pm}-\delta_{\uh_2}+\delta_{u_2^\pm})*\varphi_\epsilon$ and
$\partial_vg=(\delta_{\uh_2}-\delta_{\uh_1})*\varphi_\epsilon$, we get
\[
 \lim_{\epsilon\to0}\int_{Z\times\R}\psi_R\,d\Resto[g]=\int_0^T\!\int_{\mathcal N}\mathcal H(u_1,u_2)\,\kappa(x/R)\,d\H^{n-1}\,dt ,
\]
where
\[
\begin{split}
\mathcal H(u_1,u_2) := {} &
-\big[\chi(u_1^+,u_1^-)-\chi(u_1^+,\uh_1)-\chi(u_1^+,u_2^-)+\chi(u_1^+,\uh_2)\big]\,h(u_1^+)
\\ &
+\big[\chi(u_2^+,u_1^-)-\chi(u_2^+,\uh_1)-\chi(u_2^+,u_2^-)+\chi(u_2^+,\uh_2)\big]\,h(u_2^+)
\\ &
-\big[\chi(u_1^-,u_1^+)-\chi(u_1^-,\uh_1)-\chi(u_1^-,u_2^+)+\chi(u_1^-,\uh_2)\big]\,h(u_1^-)
\\ &
+\big[\chi(u_2^-,u_1^+)-\chi(u_2^-,\uh_1)-\chi(u_2^-,u_2^+)+\chi(u_2^-,\uh_2)\big]\,h(u_2^-).
\end{split}
\]
Indeed, after integration by parts each velocity integral is bounded by a fixed multiple of $C_M$,
since $|g^\pm-g|\leq2$ and the mollified atoms have unit mass. This justifies dominated convergence
for the remainder as well.

\smallskip
\noindent
\textit{Conclusion.}
Combining these estimates for fixed $R$ and using $T\H^{n-1}(\mathcal N)<\infty$,
we may now let $R\to\infty$ by dominated convergence. The endpoint integrals converge since
$\int_\R|f_1-f_2|\,dv=|u_1-u_2|$ a.e.\ in space at both endpoints. We obtain \eqref{f:contr} with
\[
\begin{split}
 \W(u_1,u_2)={}&Q(u_1)+Q(u_2)+\mathcal H(u_1,u_2)\\
 &-D_1(u_2^+)-D_1(u_2^-)-D_2(u_1^+)-D_2(u_1^-).
\end{split}
\]
To see the cancellations, set $p_i=u_i^+$ and $\ell_i=u_i^-$. For this calculation alone, write $P=B^+$ and $L=B^-$.
The terms involving only one solution in $\mathcal H$ cancel $Q(u_1)+Q(u_2)$.
For $i\ne j$ the remaining terms at $v=p_i$ combine as
\[
\begin{split}
 h(v)\big[\chi(v,\ell_j)-\chi(v,\uh_j)\big]-D_j(v)
 & =P(v)\big[\chi(v,\ell_j)-\chi(v,p_j)\big]\\
 &\quad +P(p_j)\chi(v,p_j)-L(\ell_j)\chi(v,\ell_j).
\end{split}
\]
At $v=\ell_i$ the same identity holds with $\chi(v,p_j)$ in place of $\chi(v,\ell_j)$ on the left
and $L(v)$ in place of $P(v)$ on the right.
Summing and using $\chi(a,b)+\chi(b,a)=1$ gives the following coefficients.
\[
\begin{array}{c|c}
\text{trace value} & \text{coefficient in }\W\\ \hline
B^+(u_1^+) & 2\chi(u_2^+,u_1^+)\\
B^+(u_2^+) & 2\chi(u_1^+,u_2^+)\\
B^-(u_1^-) & -2\chi(u_2^-,u_1^-)\\
B^-(u_2^-) & -2\chi(u_1^-,u_2^-)\\
B^+(u_j^-),\ B^-(u_j^+),\ j=1,2 & 0
\end{array}
\]
Hence
\[
\begin{split}
\W(u_1,u_2)= {} & 2\chi(u_2^+,u_1^+)B^+(u_1^+)+2\chi(u_1^+,u_2^+)B^+(u_2^+)
\\ & -2\chi(u_2^-,u_1^-)B^-(u_1^-)-2\chi(u_1^-,u_2^-)B^-(u_2^-).
\end{split}
\]
By the Rankine--Hugoniot conditions $B^-(u_j^-)=B^+(u_j^+)$ and using again $\chi(a,b)+\chi(b,a)=1$, this is exactly \eqref{57bis}.
\qed

\section{\texorpdfstring{Comparison with \cite{CDD} and \cite{CD2}}{Comparison with Crasta, De Cicco and De Philippis (2015) and Crasta and De Cicco (2017)}}\label{app:CDD}

For the reader's convenience, we recall the assumptions and the main results of \cite{CDD}, and we compare them with ours.
The relation with \cite{CD2} is described in Remark~\ref{r:CD2}.

\subsection{Assumptions of \texorpdfstring{\cite{CDD}}{Crasta, De Cicco and De Philippis (2015)}}
Let $\A\in L^\infty(\R^n\times\R;\R^n)$ be such that:
\begin{itemize}
\setlength\itemsep{3pt}
\item[(H1)] There exists a set $\mathcal C_{\A}$ with $\Leb{n}(\mathcal C_{\A})=0$ such that $\A(x,\cdot)\in C^1(\R)$ for every
$x\in\R^n\setminus\mathcal C_{\A}$, and $\A(\cdot,v)\in SBV(\R^n)$ for every $v\in\R$.
\item[(H2)] There exists a constant $M$ such that $|\partial_v\A(x,v)|\leq M$ for every $x\in\R^n\setminus\mathcal C_{\A}$ and $v\in\R$.
\item[(H3)] There exists a modulus of continuity $\omega$ such that
$|\partial_v\A(x,u)-\partial_v\A(x,w)|\leq\omega(|u-w|)$ for every $x\in\R^n\setminus\mathcal C_{\A}$ and $u,w\in\R$.
\item[(H4)] There exists $g_1\in L^1(\R^n)$ such that
$|\nabla_x\A(x,u)-\nabla_x\A(x,w)|\leq g_1(x)\,|u-w|$ for every $x\in\R^n\setminus\mathcal C_{\A}$ and $u,w\in\R$,
where $\nabla_x\A(x,v)$ denotes the approximate gradient of $x\mapsto\A(x,v)$.
\item[(H5)] The measure $\sigma_{\A}:=\bigvee_{v\in\R}|D_x\A(\cdot,v)|$ satisfies $\sigma_{\A}(\R^n)<+\infty$.
\item[(H6)] The set
$\mathcal N_{\A}:=\big\{x\in\R^n:\ \liminf_{r\to0}\sigma_{\A}(B_r(x))/r^{n-1}>0\big\}$,
which is countably $\H^{n-1}$-rectifiable, satisfies $\H^{n-1}(\mathcal N_{\A})<+\infty$.
\item[(H7)] There exist $g_2\in L^1(\R^n)$ and a modulus of continuity $\omega$ such that, outside a single
$\Leb{n}$-null set of $x$'s,
$|\nabla_x\partial_v\A(x,u)-\nabla_x\partial_v\A(x,w)|\leq g_2(x)\,\omega(|u-w|)$
for all $u,w\in\R$ (see \cite[Lemma~2.2]{CDD}).
\end{itemize}

\subsection{Results of \texorpdfstring{\cite{CDD}}{Crasta, De Cicco and De Philippis (2015)}}
Under (H1)--(H7), the equivalence of entropy and kinetic solutions and the $L^1$-contraction estimate
\eqref{eq:contrattivo} are stated in \cite[Theorems~3.9 and~3.5]{CDD}, respectively.
The entropy formulation in \cite[Definition~3.2]{CDD} uses the one-sided limits $\A^\pm$ on $\mathcal N_{\A}$
from the chain rule of \cite[Theorem~3.2]{ACDD}. Following the orientation in \cite[(7)]{CDD},
we use the jump $A_i^+-A_i^-$ in the singular part of the frozen divergence.
For the construction of the kinetic measure in the normalized case see Remark~\ref{r:normalization}.

\subsection{Comparison}
In several space dimensions, the Lipschitz-type condition (H4) on the approximate gradient $\nabla_x\A$
(which implies the bound $|\nabla_x\partial_v\A|\leq g_1$)
is replaced in the present paper by a bound on the divergence only, and the continuity condition (H7) on $\nabla_x\partial_v\A$ is not needed.
For fluxes normalized by $\A(\cdot,0)=0$, our assumptions are weaker than those of \cite{CDD}
even in one space dimension, since (H7) is not required (see Remark~\ref{r:CDD}(c)).
The precise relation between the two settings is described in the following remark.

\begin{remark}[Comparison with \cite{CDD}]\label{r:CDD}
Theorem~\ref{thm:uniquenessentropic} recovers \cite[Theorem~3.5]{CDD} for fluxes $\A$ with $\A(\cdot,0)=0$.
This normalization, which holds in our setting since $\B(\cdot,0)=0$, is not restrictive when $\Div_x\A(\cdot,0)=0$:
replacing $\A$ by $\A-\A(\cdot,0)$ changes neither the equation nor the entropy inequalities of \cite[Definition~3.2]{CDD},
and preserves (H1)--(H7) (with $\sigma_{\A}$ replaced by a measure not larger than $2\sigma_{\A}$).
If $\Div_x\A(\cdot,0)\neq0$, the equation of \cite{CDD} becomes \eqref{f:scalar} with the source term $-\Div_x\A(\cdot,0)$,
which is not considered here.

(a) Let $\A$ satisfy assumptions (H1)--(H7) of \cite{CDD} and $\A(\cdot,0)=0$, and let $\bsmall:=\partial_v\A$, so that $\B=\A$.
Then (b1) follows from (H2), (b2) from (H1), and (b8) from (H3).
For $h\neq0$, the divergence of $(\A(\cdot,v+h)-\A(\cdot,v))/h$ has absolutely continuous part bounded by $C_n\,g_1\,\Leb{n}$ by (H4),
no Cantor part, and jump part bounded by $2M\,\H^{n-1}\res\mathcal N_{\A}$, where $\mathcal N_{\A}$ is the countably $\H^{n-1}$-rectifiable set
of (H6) (denoted by $\mathcal N$ in \cite[Section~2.3]{CDD}), defined through the lower $(n-1)$-dimensional density of the measure $\sigma_{\A}$ of (H5);
it contains the jump sets of all the fields $\A(\cdot,v)$ and satisfies $\H^{n-1}(\mathcal N_{\A})<+\infty$ by (H6)
(see \cite[(7)--(9)]{CDD}).
Letting $h\to0$ in distributions gives $\bsmall(\cdot,v)\in\DM(\R^n)$ and
\[
 |\Div_x\bsmall(\cdot,v)|\leq C_ng_1\Leb{n}+2M\,\H^{n-1}\res\mathcal N_{\A}=:\mu .
\]
Thus $\sigma\leq\mu$, a finite measure with no Cantor part. To see the required inclusion
$\mathcal N\subseteq\mathcal N_{\A}$ up to an $\H^{n-1}$-null set, recall that, for any finite positive
measure $\lambda$ and any $\lambda$-null Borel set $E$, the upper $(n-1)$-dimensional density of $\lambda$
vanishes $\H^{n-1}$-a.e.\ on $E$ (see \cite[Theorem~2.56 and~(2.41)]{AFP}).
Apply this fact to $g_1\Leb{n}$ on the set where its upper $(n-1)$-dimensional density is positive
(which is $\Leb{n}$-null by differentiation), and to $\H^{n-1}\res\mathcal N_{\A}$ on the complement of $\mathcal N_{\A}$.
This proves the inclusion, hence (b3)--(b7).

With matching orientations the $SBV$ traces satisfy
$\A^\pm(x,v)\cdot\nu_{\mathcal N}=B^\pm(x,v)$ on $\mathcal N$.
Outside a single $\H^{n-1}$-null subset of $\mathcal N$, this holds first for every rational $v$ and then,
by continuity, for every real $v$.
Writing $\sigma\res(\R^n\setminus\mathcal N)=s_a\Leb{n}$, we likewise have
\[
 \operatorname{tr}(\nabla_x\A(x,v))=s_a(x)\F(x,v)
 \qquad\text{for $\Leb{n}$-a.e.\ $x$ and all $v$.}
\]
Indeed, this identity for the absolutely continuous density holds for each rational $v$.
Both sides extend continuously in $v$ on a common full-measure set by (H4) and \eqref{f:estiv},
with the right-hand side zero where $s_a=0$.
Furthermore, the jump term of \cite[(16)]{CDD} vanishes on $\mathcal N_{\A}\setminus\mathcal N$: indeed, $\Div^j_x\A(\cdot,v)$ is concentrated on
$\jump{\Div_x\A(\cdot,v)}\subseteq\mathcal N$, so that $(A^+-A^-)(x,v)\cdot\nu=0$ for $\H^{n-1}$-a.e.\ $x\in\mathcal N_{\A}\setminus\mathcal N$ and every rational $v$,
hence, by continuity in $v$, for every $v$.
The same identities hold for the entropy flux by integration in $v$. More explicitly,
integration by parts gives $\eeta(x,v)=S'(v)\A(x,v)-\int_0^v S''(w)\A(x,w)\,dw$.
Taking the frozen divergence and using the preceding identities yields the density
$\int_0^v S'(w)\f(x,w)\,dw$ with respect to $\sigma$.
Thus the entropy inequalities agree with \eqref{f:distr} for a fixed representative.

(b) Let $u$ be an entropy solution in the sense of \cite[Definition~3.2]{CDD}, and fix a bounded Borel
representative $\uh$ for which the entropy inequalities hold.
Let $u^\wedge(t,x)\leq u^\vee(t,x)$ denote the approximate lower and upper limits of $u(t,\cdot)$ at $x$;
for instance, $u^\wedge(t,x)=\sup\{s\in\mathbb Q:\ \lim_{r\to0}\meantext{B_r(x)}(s-u(t,y))^+\,dy=0\}$.
For fixed $r>0$ these averages are continuous in $(t,x)$ by $L^1$ continuity in time and continuity of translations.
It suffices to take $r=1/k$, since for $1/(k+1)\leq r\leq1/k$ the average of a nonnegative function
is bounded by $((k+1)/k)^n$ times its average over $B_{1/k}(x)$.
Thus $u^\wedge$ and, by applying the same argument to $-u$, $u^\vee$ are Borel.
Also $\|u(t,\cdot)\|_\infty\leq\|u\|_\infty$ for every $t$, by $L^1$ continuity and approximation
by times at which the bound holds. In particular both approximate limits obey the same bound everywhere.
Let $\check u:=\min\{\max\{\uh,u^\wedge\},u^\vee\}$ be the projection of $\uh$ onto $[u^\wedge,u^\vee]$.
For every $t$, $\check u(t,\cdot)$ coincides with $\widetilde u(t,\cdot)$ at every point of approximate continuity of $u(t,\cdot)$, hence $\Leb{n}$-a.e.;
for a.e.\ $t$, $u^\wedge(t,\cdot)=\min\{u^-,u^+\}$ and $u^\vee(t,\cdot)=\max\{u^-,u^+\}$ $\H^{n-1}$-a.e.\ on $J_{u(t,\cdot)}$.
Then $\check u$ is a Borel function and a good representative, and $u$ is an entropy solution in the sense of Definition~\ref{d:entrsol} with $\check u$.
Indeed, $\check u$ differs from $\uh$ only on $(0,T)\times\mathcal N$, up to an $\Leb{1}\otimes(\Leb{n}+\sigma)$-null set.
To check the inequality on the cylinder, write $\ell=u^-$, $r=u^+$, $a=\uh$ and $q=B^-(\ell)=B^+(r)$.
The derivation of \eqref{f:EC0.5} uses only the bounded Borel representative, before imposing the interval condition.
By Rankine--Hugoniot the inequality reads
\[
 \int_a^r [q-B^+(v)]S''(v)\,dv-\int_a^\ell [q-B^-(v)]S''(v)\,dv\leq0 .
\]
With $J_{a,b}(v)=\sign(b-a)\one_{I(a,b)}(v)$ in the convention of Section~\ref{s:analysis},
the kernel multiplying $S''$ is
\[
 K_a(v)=[q-B^+(v)]J_{a,r}(v)-[q-B^-(v)]J_{a,\ell}(v).
\]
Every nonnegative smooth compactly supported function is the second derivative of a convex entropy.
Taking a countable dense family of such tests on a compact exhaustion of $\R$, we obtain
$K_a\leq0$ for a.e.\ $v$ at $\H^n$-a.e.\ point of the cylinder.
Projecting $a$ onto $[\min\{\ell,r\},\max\{\ell,r\}]$ leaves the kernel unchanged in the interior
and makes it zero outside the interval. Its endpoints are $dv$-negligible, also when $\ell=r$.
The projected kernel is therefore nonpositive a.e., which proves the entropy inequality for $\check u$.

(c) Assumption (H7) does not follow from (b1)--(b8), even for $n=1$.
Let $\rho\in C^1_c(\R)$ be nonzero and choose $0\leq\xi\leq1$ in $C_c^\infty(\R)$
equal to one on a neighborhood of $\spt\rho\cup(\spt\rho-1)$. Set
\[
 \bsmall(x,v)=\rho(x)\xi(v)\min\{(x-v)^+,1\}.
\]
Then $\B$ is bounded, (b1)--(b8) hold with $\sigma\leq(|\rho'|+|\rho|)\Leb{1}$ and $\mathcal N=\emptyset$,
and $v\mapsto\partial_x\bsmall(x,v)$ has jumps of size $|\rho(x)|$ at $v=x-1$ and $v=x$ wherever $\rho(x)\ne0$.
In particular no choice of values at the corners restores (H7).
\end{remark}

\begin{remark}[Comparison with \cite{CD2}]\label{r:CD2}
In \cite[Theorem~5.5]{CD2} the $L^1$-contraction is stated for entropy solutions
in $C([0,T];L^1(\R^n))\cap L^\infty((0,T)\times\R^n)\cap BV((0,T)\times\R^n)$,
under the assumptions of \cite[Section~5]{CD2}. By slicing and Lemma~\ref{le:uBV}, the space-time $BV$
condition is equivalent for weak solutions under (b1)--(b8) to the spatial condition in our introduction.
In \cite[Section~5, (ii$'$)]{CD2} the field $\bsmall(\cdot,v)$ is required to be a divergence-measure field
without Cantor part for a.e.\ $v$, with the local convention of \cite[Section~4.1]{CD2}.
The set $\mathcal N$ defined using the lower density of $\sigma$ in \cite[(14)]{CD2}
is assumed countably $\H^{n-1}$-rectifiable with finite measure.
The following additional assumptions are made in \cite[Section~5]{CD2}.
\begin{itemize}
\item[(iv$'$)] There exists $g_1\in L^1_{\rm loc}(\R^n)$ such that the densities of the absolutely continuous parts satisfy
\[
 |\Div^a_x\bsmall(x,v)-\Div^a_x\bsmall(x,w)|\leq g_1(x)|v-w|
 \qquad\text{for all }v,w\in\R.
\]
\item[(vi)] For every $v$, the averages of $\bsmall(\cdot,v)$ over $B_r(x)$ converge as $r\to0$
for $\H^{n-1}$-a.e.\ $x\notin\mathcal N$.
\item[(vii)] For every $v$, $\bsmall(\cdot,v)$ admits strong traces on $\mathcal N$.
\end{itemize}
None of these assumptions follows from (b1)--(b8). For (iv$'$) and (vii) this is shown by the flux
in Remark~\ref{r:CDD}(c) and by Example~\ref{ex:flux}, respectively.
For (vi), let $n=2$ and $\bsmall(x,v):=(0,h(x_1)\,q(v))$, with $h(0)=0$, $h(s)=\sign(\sin(\log|s|))$ for $s\ne0$ and $q\in C_b(\R)$, $q\not\equiv0$.
Then (b1)--(b8) hold with $\sigma=0$ and $\mathcal N=\emptyset$, but, if $q(v)\neq0$, at every point $x$ of $\{x_1=0\}$
the averages of $\bsmall(\cdot,v)$ on $B_r(x)$ fail to converge. Indeed, the average of $h$ in the first
coordinate over this ball is $\pi^{-1}\int_{B_1(0)} h(ry_1)\,dy$.
At $r=1$ it is strictly negative, since $h(y_1)=-1$ for $e^{-\pi}<|y_1|<1$ and the remaining strip has area at most $4e^{-\pi}<\pi/2$.
Replacing $r$ by $e^{-\pi}r$ reverses its sign, proving the assertion.
On the other hand, in \cite[Section~5]{CD2} $\bsmall$ is only required to be locally bounded and $\sigma$ to be a Radon measure,
while (b1) and (b7) are global conditions.
A global bound on $\bsmall$ is implicit in the constant $M$ of \cite[(24)]{CD2}.
Local boundedness alone does not ensure the contraction on $\R^n$, as the following example shows.
Let $n=3$, write $x=(s,y)\in\R\times\R^2$, and set $\bsmall(x,v)=b(x):=e^{-2s}(1,y)$, so that $\B(x,v)=v\,b(x)$.
Since $b$ is smooth and $\Div b=0$, all the assumptions listed in \cite[Section~5]{CD2} hold, with $\sigma=0$ and $\mathcal N=\emptyset$.
Let $g\in C^\infty_c((0,T))$ and $h\in C^\infty_c(\R^2)$ be nonnegative and nonzero, extend $g$ by zero to $\R$, and set
\[
 u(t,s,y):=g(t-r)\,h(Y),\qquad r:=\tfrac12e^{2s},\quad Y:=e^{-s}y .
\]
Since $b\cdot\nabla r=1$ and $b\cdot\nabla Y=0$, we have $\partial_tS(u)+\Div[b\,S(u)]=0$ for every $S\in C^2(\R)$.
The change of variables $(s,y)\mapsto(r,Y)$ has unit Jacobian, hence $\|u(t,\cdot)\|_{L^1}=\|h\|_{L^1}\int_0^tg(\tau)\,d\tau$,
and $u\in C([0,T];L^1(\R^3))$ by the continuity of translations.
Moreover $\partial_tu=g'(t-r)h(Y)$, $\partial_su=-2rg'(t-r)h(Y)-g(t-r)\,Y\cdot\nabla h(Y)$ and $\nabla_yu=(2r)^{-1/2}g(t-r)\nabla h(Y)$ are integrable,
since $r^{-1/2}$ is integrable near $r=0$.
Therefore $u\in C([0,T];L^1(\R^3))\cap L^\infty\cap BV((0,T)\times\R^3)$ is an entropy solution with zero initial datum,
different from the zero solution: mass enters from $s=-\infty$ in finite time.

Assume now that, in addition to the conditions of \cite[Section~5]{CD2}, $\bsmall$ is bounded, $\sigma(\R^n)<+\infty$ and
$\sigma\res(\R^n\setminus\mathcal N_*)\ll\Leb{n}$, where $\mathcal N_*$ is the set defined in \cite[(14)]{CD2}.
The last property follows from the decomposition \cite[(17)]{CD2}.
Indeed, for a.e.\ $v$ the measure $\Div_x\bsmall(\cdot,v)$ has no Cantor part, and its jump part in \cite[(17)]{CD2} is concentrated on $\mathcal N_*$.
Hence it vanishes on the $\Leb{n}$-null sets disjoint from $\mathcal N_*$, and the same is true for $\sigma$ by the partition formula in Section~\ref{s:ipo}
and Remark~\ref{r:b8}.
Then Theorem~\ref{thm:uniquenessentropic} applies and gives the conclusion of \cite[Theorem~5.5]{CD2}.
To see this, note that (b8) follows from the continuity of $\bsmall(x,\cdot)$, uniform in $x$, assumed in \cite[Section~5, (i)]{CD2}.
Clearly $\mathcal N_*\subseteq\mathcal N$. The set $\mathcal N$ is $\Leb{n}$-null by differentiation, so that $\sigma(\mathcal N\setminus\mathcal N_*)=0$,
and $\H^{n-1}(\mathcal N\setminus\mathcal N_*)=0$ by the density property used in Remark~\ref{r:CDD}(a). This gives (b6),
while (b3) and (b5) follow from Remark~\ref{r:b8}.
The normal components of the strong traces of $\bsmall(\cdot,v)$ are the weak normal traces, so that,
for a fixed representative, the inequalities \cite[(29)--(30)]{CD2} coincide with \eqref{f:distr}--\eqref{def:misuraresto}.
Finally, the projection in Remark~\ref{r:CDD}(b) provides a good representative.
\end{remark}

\bigskip
\textsc{Acknowledgments.}
The authors have been supported by the Gruppo Nazionale per l'Analisi Matematica,
la Probabilit\`a e le loro Applicazioni (GNAMPA) of the Istituto Nazionale di Alta Matematica (INdAM).

\medskip
\textsc{Declaration of generative AI and AI-assisted technologies.}
During the preparation of this work the authors used Claude (Anthropic) and ChatGPT (OpenAI)
to assist with editing and revising passages, checking mathematical arguments and computations,
and cross-checking bibliographical references. The authors take full responsibility for the content of this work.

\raggedbottom

\end{document}